\documentclass[11pt,oneside]{amsart}
\PassOptionsToPackage{nameinlink,capitalise,sort}{cleveref}
\usepackage[T1]{fontenc}
\usepackage[latin9]{inputenc}
\usepackage{color}
\usepackage{colortbl}
\usepackage{float}
\usepackage{booktabs}
\usepackage{mathtools}
\usepackage{amsbsy}
\usepackage{amstext}
\usepackage{amsthm}
\usepackage{amssymb}
\usepackage[a4paper]{geometry}
\usepackage[pdfusetitle,
 bookmarks=true,bookmarksnumbered=false,bookmarksopen=false,
 breaklinks=false,pdfborder={0 0 1},backref=false,colorlinks=true]
 {hyperref}
\hypersetup{
 allcolors={[rgb]{0,0.2,0.6}}}

\makeatletter

\providecommand{\tabularnewline}{\\}

\numberwithin{equation}{section}

\usepackage{shuffle}
\usepackage[geometry]{ifsym}
\usepackage{needspace}\usepackage{tikz}
\usetikzlibrary{arrows.meta,decorations.markings}

\usepackage{crossreftools}

\AddToHook{begindocument/end}{%
  \crefname{thm}{Theorem}{Theorems}%
  \Crefname{thm}{Theorem}{Theorems}%

  \crefname{lem}{Lemma}{Lemmas}%
  \Crefname{lem}{Lemma}{Lemmas}%

  \crefname{prop}{Proposition}{Propositions}%
  \Crefname{prop}{Proposition}{Propositions}%

  \crefname{cor}{Corollary}{Corollaries}%
  \Crefname{cor}{Corollary}{Corollaries}%

  \crefname{defn}{Definition}{Definitions}%
  \Crefname{defn}{Definition}{Definitions}%
}

\makeatother

\theoremstyle{plain}
\newtheorem*{thm*}{\protect\theoremname}
\newtheorem{thm}{\protect\theoremname}[section]
\theoremstyle{definition}
\newtheorem{defn}{\protect\definitionname}[section]
\theoremstyle{remark}
\newtheorem{rem}[thm]{\protect\remarkname}
\theoremstyle{definition}
\newtheorem{example}{\protect\examplename}[section]
\theoremstyle{plain}
\newtheorem{lem}[thm]{\protect\lemmaname}
\newtheorem{prop}[thm]{\protect\propositionname}
\newtheorem{cor}[thm]{\protect\corollaryname}

\usepackage{cleveref}
\AddToHook{env/rem/begin}{\crefalias{thm}{rem}}
\AddToHook{env/lem/begin}{\crefalias{thm}{lem}}
\AddToHook{env/prop/begin}{\crefalias{thm}{prop}}
\AddToHook{env/cor/begin}{\crefalias{thm}{cor}}
\crefname{cor}{corollary}{corollaries}
\Crefname{cor}{Corollary}{Corollaries}
\crefname{defn}{definition}{definitions}
\Crefname{defn}{Definition}{Definitions}
\crefname{example}{example}{examples}
\Crefname{example}{Example}{Examples}
\crefname{lem}{lemma}{lemmas}
\Crefname{lem}{Lemma}{Lemmas}
\crefname{prop}{proposition}{propositions}
\Crefname{prop}{Proposition}{Propositions}
\crefname{rem}{remark}{remarks}
\Crefname{rem}{Remark}{Remarks}
\crefname{thm}{theorem}{theorems}
\Crefname{thm}{Theorem}{Theorems}
\providecommand{\corollaryname}{Corollary}
\providecommand{\definitionname}{Definition}
\providecommand{\examplename}{Example}
\providecommand{\lemmaname}{Lemma}
\providecommand{\propositionname}{Proposition}
\providecommand{\remarkname}{Remark}
\providecommand{\theoremname}{Theorem}

\begin{document}
\global\long\def\bshuffle{\mathbin{\vcenter{\hbox{\normalfont\SmallDiamondshape}}}}%
\global\long\def\mbshuffle{\mathbin{\vcenter{\hbox{\normalfont\SmallRightDiamond}}}}%

\address[Minoru Hirose]{Graduate School of Science and Engineering, Kagoshima University, 1-21-35 Korimoto, Kagoshima, Kagoshima 890-0065, Japan}
\email{hirose@sci.kagoshima-u.ac.jp}
\address[Nobuo Sato]{Department of Mathematics, National Taiwan University, No. 1, Sec. 4, Roosevelt Rd., Taipei 10617, Taiwan (R.O.C.)}
\email{nbsato@ntu.edu.tw}
\title[Sandwiched cyclic sums]{The sandwiched cyclic sum formula and iterated integrals on loops}
\author{Minoru Hirose and Nobuo Sato}
\begin{abstract}
We introduce the sandwiched cyclic sum formula for multiple zeta values,
which generalizes both the cyclic sum formula of Hoffman and Ohno
and the derivation relations of Ihara, Kaneko and Zagier for $n\geq2$.
We extend this formula to iterated integrals with arbitrary poles
along paths with transverse self-intersections. Each self-intersection
gives rise to a correction term expressed as a product of an iterated
integral along the complementary path and an iterated integral along
the loop cut out at the crossing. We also establish a twisted version
of the formula for affine transformations of finite order. Finally,
we determine the dimension of the space of sandwiched cyclic sum relations
among multiple zeta values in each weight.
\end{abstract}

\maketitle
\tableofcontents{}

\section{Introduction\label{sec:intro}}

This paper presents a broad generalization of the cyclic sum formula.
In the introduction, we develop it in stages, starting with the classical
case.

\subsection{The classical cyclic sum formula\label{subsec:classical}}

We use the increasing-index convention for multiple zeta values:
\[
\zeta(k_{1},\ldots,k_{d})=\sum_{0<n_{1}<\cdots<n_{d}}\frac{1}{n^{k_{1}}_{1}\cdots n^{k_{d}}_{d}},\qquad k_{j}\ge1,\quad k_{d}\ge2.
\]

\begin{thm*}[Hoffman--Ohno \cite{HO}]
Let $(k_{i})_{i\in\mathbb{Z}/d\mathbb{Z}}$ be a tuple of positive
integers with at least one entry greater than $1$. Then 
\begin{equation}
\sum_{i\in\mathbb{Z}/d\mathbb{Z}}\zeta(k_{i+1},\ldots,k_{i+d-1},k_{i}+1)=\sum_{i\in\mathbb{Z}/d\mathbb{Z}}\sum^{k_{i}-1}_{h=1}\zeta(h,k_{i+1},\ldots,k_{i+d-1},k_{i}+1-h).\label{eq:classical}
\end{equation}
\end{thm*}
Throughout this paper, a path is a continuous map $\gamma\colon[a,b]\to\mathbb{C}$
that is $C^{1}$ on each closed subinterval of a finite partition
of $[a,b]$. At the endpoints of each subinterval, derivatives are
understood as one-sided derivatives.

Let $\Sigma\subseteq\mathbb{C}$. A path $\gamma\colon[a,b]\to\mathbb{C}$
is called \emph{$\Sigma$-admissible} if $\gamma((a,b))\cap\Sigma=\varnothing$
and its one-sided derivative is nonzero at each endpoint of $[a,b]$
that maps into $\Sigma$.
\begin{defn}[Words and integration]
\label{def:integral} For $\Sigma\subseteq\mathbb{C}$ and $p,q\in\mathbb{C}$,
let $\mathcal{A}_{\Sigma}=\mathbb{Q}\langle e_{a}\mid a\in\Sigma\rangle$
be the free associative algebra with concatenation product. For a
word $W$ in the letters $e_{a}$, we denote its length by $|W|$.
The space of admissible full words with endpoints $p,q$ is the subspace
of $e_{p}\mathcal{A}_{\Sigma}e_{q}$ given by 
\[
\mathcal{A}^{p,q}_{\Sigma}=\mathbb{Q}e_{p}e_{q}\oplus\bigoplus_{k\ge1}\ \bigoplus_{\substack{a_{1},\ldots,a_{k}\in\Sigma\\
a_{1}\ne p,\ a_{k}\ne q
}
}\mathbb{Q}e_{p}e_{a_{1}}\cdots e_{a_{k}}e_{q}.
\]
Let $\gamma\colon[0,1]\to\mathbb{C}$ be a $\Sigma$-admissible path
from $p$ to $q$. Define the $\mathbb{Q}$-linear map $I_{\gamma}\colon\mathcal{A}^{p,q}_{\Sigma}\to\mathbb{C}$
by
\begin{equation}
\begin{aligned}I_{\gamma}(e_{p}e_{c_{1}}\cdots e_{c_{n}}e_{q}) & =\int_{0<u_{1}<\cdots<u_{n}<1}\prod^{n}_{j=1}\frac{\,\mathrm{d}\gamma(u_{j})}{\gamma(u_{j})-c_{j}}, & I_{\gamma}(e_{p}e_{q}) & =1.\end{aligned}
\label{eq:wordintegral}
\end{equation}
We also write $I_{\gamma}(e_{p}ve_{q})$ as $I_{\gamma}(p;v;q)$ for
$e_{p}ve_{q}\in\mathcal{A}^{p,q}_{\Sigma}$.
\end{defn}

The map $I_{\gamma}$ is invariant under homotopies through $\Sigma$-admissible
paths with fixed endpoints.

Let $\mathrm{dch}\colon[0,1]\to\mathbb{C}$ be the straight path from
$0$ to $1$. Then multiple zeta values can be expressed as
\begin{equation}
I_{\mathrm{dch}}(0;e_{1}e^{k_{1}-1}_{0}\cdots e_{1}e^{k_{d}-1}_{0};1)=(-1)^{d}\zeta(k_{1},\ldots,k_{d})\qquad k_{j}\ge1,\quad k_{d}\ge2.\label{eq:zetawords}
\end{equation}
For instance, $I_{\mathrm{dch}}(e_{0}e_{1}e_{0}e_{1})=-\zeta(2)$.
\begin{defn}[Labelled rotations]
\label{def:rotation} For a nonempty word $B=e_{b_{1}}\cdots e_{b_{m}}$
with $m>0$ and each $\rho\in\mathbb{Z}/m\mathbb{Z}$, put 
\[
B^{\rho}=e_{b_{\rho+1}}\cdots e_{b_{\rho+m}},\qquad\widetilde{B^{\rho}}=e_{b_{\rho}}\cdots e_{b_{\rho+m}}.
\]
\end{defn}

For example, when $B=e_{a}e_{b}e_{c}$, 
\[
\{B^{\rho}\,\vert\,\rho\}=\{e_{a}e_{b}e_{c},e_{b}e_{c}e_{a},e_{c}e_{a}e_{b}\},\quad\{\widetilde{B^{\rho}}\,\vert\,\rho\}=\{e_{a}e_{b}e_{c}e_{a},e_{b}e_{c}e_{a}e_{b},e_{c}e_{a}e_{b}e_{c}\}.
\]
For the index tuple in \eqref{eq:classical}, take $B=e_{1}e^{k_{1}-1}_{0}\cdots e_{1}e^{k_{d}-1}_{0}$
and put $m=|B|$. The classical formula has the equivalent word form
\[
I_{\mathrm{dch}}\left(\sum_{\rho\in\mathbb{Z}/m\mathbb{Z}}\bigl(e_{0}B^{\rho}e_{0}e_{1}+e_{0}e_{1}B^{\rho}e_{1}-e_{0}\widetilde{B^{\rho}}e_{1}\bigr)\right)=0
\]
since
\begin{align*}
\sum_{\rho\in\mathbb{Z}/m\mathbb{Z}}e_{0}\widetilde{B^{\rho}}e_{1} & =\sum_{\substack{\rho\in\mathbb{Z}/m\mathbb{Z}\\
\text{\ensuremath{B^{\rho}} begins with \ensuremath{e_{0}}}
}
}e_{0}B^{\rho}e_{0}e_{1}+\sum_{\substack{\rho\in\mathbb{Z}/m\mathbb{Z}\\
\text{\ensuremath{B^{\rho}} ends with \ensuremath{e_{1}}}
}
}e_{0}e_{1}B^{\rho}e_{1},\\
\sum_{\substack{\rho\in\mathbb{Z}/m\mathbb{Z}\\
\text{\ensuremath{B^{\rho}} begins with \ensuremath{e_{1}}}
}
}e_{0}B^{\rho}e_{0}e_{1} & =\sum_{i\in\mathbb{Z}/d\mathbb{Z}}e_{0}\left(e_{1}e^{k_{i+1}-1}_{0}\cdots e_{1}e^{k_{i+d}-1}_{0}\right)e_{0}e_{1},\\
\sum_{\substack{\rho\in\mathbb{Z}/m\mathbb{Z}\\
\text{\ensuremath{B^{\rho}} ends with \ensuremath{e_{0}}}
}
}e_{0}e_{1}B^{\rho}e_{1} & =\sum_{i\in\mathbb{Z}/d\mathbb{Z}}\sum^{k_{i}-1}_{h=1}e_{0}e_{1}\left(e^{h-1}_{0}e_{1}e^{k_{i+1}-1}_{0}\cdots e_{1}e^{k_{i+d-1}-1}_{0}e_{1}e^{k_{i}-h}_{0}\right)e_{1}.
\end{align*}
Every word of length $m$ over $\{e_{0},e_{1}\}$ that contains both
letters is a cyclic rotation of a word of the form $e_{1}e^{k_{1}-1}_{0}\cdots e_{1}e^{k_{d}-1}_{0}$,
where $k_{1},\ldots,k_{d}$ are positive integers and $k_{i}>1$ for
at least one $i$. For $B\in\{e^{m}_{0},e^{m}_{1}\}$, we can evaluate
the cyclic sum directly. Thus every word $B$ of length $m$ over
$\{e_{0},e_{1}\}$ satisfies
\begin{equation}
I_{\mathrm{dch}}\left(\sum_{\rho\in\mathbb{Z}/m\mathbb{Z}}\bigl(e_{0}B^{\rho}e_{0}e_{1}+e_{0}e_{1}B^{\rho}e_{1}-e_{0}\widetilde{B^{\rho}}e_{1}\bigr)\right)=m\zeta(m+1)\left((-1)^{m}\mathbf{1}_{\{B=e^{m}_{1}\}}-\mathbf{1}_{\{B=e^{m}_{0}\}}\right).\label{eq:classword}
\end{equation}

\subsection{Sandwiched cyclic sum formula for multiple zeta values}
\begin{defn}[Sandwiched cyclic sum of words]
\label{def:insertion} Let $A=e_{a_{0}}\cdots e_{a_{k+1}}$ and $B=e_{b_{1}}\cdots e_{b_{m}}$
be words in $\mathcal{A}_{\mathbb{C}}$ with $k\geq0$ and $m\geq1$.
Define 
\begin{equation}
S(A;B)=\sum_{\rho\in\mathbb{Z}/m\mathbb{Z}}\left(\sum_{A=A'e_{a}A''}A'e_{a}B^{\rho}e_{a}A''-\sum_{\substack{A=A'A''\\
A',A''\ne1
}
}A'\widetilde{B^{\rho}}A''\right).\label{eq:S}
\end{equation}
The first sum runs over the letter positions of $A$, including the
initial and terminal positions. Its factors $A',A''$ may be empty.
The second sum runs over the gaps between consecutive letters of $A$,
so both factors are nonempty. Extend the operation by bilinearity.
\end{defn}

\begin{thm}[Sandwiched cyclic sum formula for MZVs]
\label{thm:mzv} For $A\in\mathcal{A}^{0,1}_{\{0,1\}}$ and a nonempty
word $B$ in $e_{0},e_{1}$ of length $m=|B|$, we have 
\[
S(A;B)\in\mathcal{A}^{0,1}_{\{0,1\}}
\]
and
\[
I_{\mathrm{dch}}\bigl(S(A;B)\bigr)=m\zeta(m+1)\,I_{\mathrm{dch}}(A)\left((-1)^{m}\mathbf{1}_{\{B=e^{m}_{1}\}}-\mathbf{1}_{\{B=e^{m}_{0}\}}\right).
\]
\end{thm}

\begin{rem}
\label{rem:mzv-index} Let $(l_{1},\ldots,l_{r})$ be the index corresponding
to the interior word of an admissible full word $A$ as in \eqref{eq:zetawords},
allowing the empty index with $\zeta(\varnothing)=1$. If $B$ contains
$e_{1}$, we may write $B=e_{1}e^{k_{1}-1}_{0}\cdots e_{1}e^{k_{d}-1}_{0}$
after a cyclic rotation, with $k_{1},\ldots,k_{d}\geq1$. We read
the subscripts of the $k_{j}$ modulo $d$. Then \Cref{thm:mzv} gives
\[
\begin{aligned} & \sum^{d}_{j=1}\zeta\bigl(k_{j+1},\ldots,k_{j+d-1},k_{j}+1,l_{1},\ldots,l_{r}\bigr)\\
 & {}+\sum^{r}_{i=1}\sum^{d}_{j=1}\left(\sum^{l_{i}-1}_{h=1}-\sum^{k_{j}-1}_{h=1}\right)\zeta\bigl(l_{1},\ldots,l_{i-1},h+1,k_{j+1},\ldots,k_{j+d-1},l_{i}+k_{j}-h,l_{i+1},\ldots,l_{r}\bigr)\\
 & {}+\sum^{r}_{i=1}\sum^{d}_{j=1}\sum^{l_{i}-1}_{h=1}\zeta\bigl(l_{1},\ldots,l_{i-1},h,k_{j},\ldots,k_{j+d-1},l_{i}+1-h,l_{i+1},\ldots,l_{r}\bigr)\\
 & {}-\sum^{r}_{i=0}\sum^{d}_{j=1}\sum^{k_{j}-1}_{h=1}\zeta\bigl(l_{1},\ldots,l_{i},h,k_{j+1},\ldots,k_{j+d-1},k_{j}+1-h,l_{i+1},\ldots,l_{r}\bigr)\\
 & \quad=\begin{cases}
0, & \text{if }k_{j}\geq2\text{ for some }j,\\
d\,\zeta(d+1)\zeta(l_{1},\ldots,l_{r}), & \text{if }k_{1}=\cdots=k_{d}=1.
\end{cases}
\end{aligned}
\]
When $r=0$, we have $A=e_{0}e_{1}$ as in \eqref{eq:classword},
and the identity reduces to the classical cyclic sum formula \eqref{eq:classical}
whenever some $k_{j}\geq2$.
\end{rem}

\begin{rem}
For $n\ge1$ define the derivation $\partial_{n}$ of $\mathcal{A}_{\{0,1\}}$
by $\partial_{n}(e_{0})=\partial_{n}(e_{1})=-e_{1}(e_{0}-e_{1})^{n-1}e_{0}$.
The derivation relation \cite[\S6]{IKZ} says that
\[
I_{\mathrm{dch}}\bigl(0;\partial_{n}u;1\bigr)=0
\]
for all $e_{0}ue_{1}\in\mathcal{A}^{0,1}_{\{0,1\}}$. Since
\[
S(e_{0}ue_{1};(e_{0}-e_{1})^{r})=r\,e_{0}(\partial_{r+1}u)e_{1},
\]
the case $B=(e_{0}-e_{1})^{r}$ of \Cref{thm:mzv} implies the derivation
relation for $\partial_{r+1}$ ($r\geq1$).
\end{rem}

\begin{rem}
We grade $\mathcal{A}^{0,1}_{\{0,1\}}$ by the number of letters between
the endpoints of a full word. Let $e_{0}ue_{1}$ range over its admissible
full words and $B$ over the words in $e_{0},e_{1}$ that contain
both letters. In weight $w\geq2$, define
\[
\begin{aligned}\mathsf{C}_{w} & =\operatorname{span}_{\mathbb{Q}}\{S(e_{0}e_{1};B)\mid|B|+1=w\},\\
\mathsf{S}_{w} & =\operatorname{span}_{\mathbb{Q}}\{S(e_{0}ue_{1};B)\mid|u|+|B|+1=w\},\\
\widetilde{\mathsf{S}}_{w} & =\mathsf{S}_{w}+\operatorname{span}_{\mathbb{Q}}\{e_{0}(\partial_{n}u)e_{1}\mid n\geq2,\ |u|+n=w\}.
\end{aligned}
\]

The space $\mathsf{C}_{w}$ is spanned by the classical cyclic sum
relations \eqref{eq:classical}. For a fixed admissible full word
$A$ and a fixed length $m\geq1$, the coefficient of $m\zeta(m+1)I_{\mathrm{dch}}(A)$
in \Cref{thm:mzv} is a linear functional on the span of all words
$B$ of length $m$ in $e_{0},e_{1}$. Its kernel is spanned by the
words containing both letters and by $(e_{0}-e_{1})^{m}$. The latter
gives the $\partial_{m+1}$-relation in the preceding remark.

Let $\mathsf{K}_{w}$ be the span of the weight-$w$ relations given
by the linear part of Kawashima\textquoteright s relation \cite[Corollary 5.5]{Kawashima},
expressed in the same word basis via \eqref{eq:zetawords}. The classical
cyclic sum relations lie in $\mathsf{K}_{w}$ \cite{TW}, as do the
derivation relations \cite{Tanaka}. However, $\mathsf{S}_{w}\not\subseteq\mathsf{K}_{w}$
in general. The first such example occurs in weight $6$, as shown
in the following table.
\begin{center}
\begin{tabular}{rrrrrr}
\toprule 
$w$ & $\dim\mathsf{C}_{w}$ & $\dim\mathsf{S}_{w}$ & $\dim\widetilde{\mathsf{S}}_{w}$ & $\dim\mathsf{K}_{w}$ & $\dim(\mathsf{K}_{w}+\mathsf{S}_{w})$\tabularnewline
\midrule
3 & 1 & 1 & 1 & 1 & 1\tabularnewline
4 & 2 & 2 & 2 & 2 & 2\tabularnewline
5 & 4 & 5 & 5 & 5 & 5\tabularnewline
6 & 6 & 10 & 10 & 10 & 11\tabularnewline
7 & 12 & 22 & 22 & 23 & 24\tabularnewline
8 & 18 & 43 & 44 & 46 & 50\tabularnewline
9 & 34 & 90 & 93 & 98 & 105\tabularnewline
10 & 58 & 181 & 190 & 200 & 217\tabularnewline
\bottomrule
\end{tabular}
\par\end{center}

\end{rem}

An explicit formula for $\dim_{\mathbb{Q}}\mathsf{S}_{w}$ is given
in \Cref{thm:dimension}.

\subsection{Multivariable generalization}

\Cref{thm:mzv} admits the following multivariable generalization.
\begin{thm}[Simple-path formula]
\label{thm:simple} Fix a set $\Sigma\subseteq\mathbb{C}$ and elements
$p,q\in\Sigma$. Let $A\in\mathcal{A}^{p,q}_{\Sigma}$ and $B=e_{b_{1}}\cdots e_{b_{m}}\in\mathcal{A}_{\Sigma}$
with $m\geq1$. If $p=q$, assume that the coefficient of $e_{p}e_{p}$
in $A$ is zero. Let $\gamma$ be a $\Sigma$-admissible path from
$p$ to $q$ whose restriction to $(0,1)$ is injective. Then $S(A;B)\in\mathcal{A}^{p,q}_{\Sigma}$
and 
\[
I_{\gamma}(S(A;B))=m\zeta(m+1)\,I_{\gamma}(A)\left((-1)^{m}\mathbf{1}_{\{B=e^{m}_{q}\}}-\mathbf{1}_{\{B=e^{m}_{p}\}}\right).
\]
\end{thm}

\begin{example}[Sandwiched cyclic sums for refined symmetric multiple zeta values]
\label{ex:refined-symmetric} Let $r\geq0$ and $d\geq1$ be integers,
and let $l_{1},\ldots,l_{r},k_{1},\ldots,k_{d}$ be positive integers.
Set 
\[
A=e_{0}e_{1}e^{l_{1}-1}_{0}\cdots e_{1}e^{l_{r}-1}_{0}e_{1}e_{0},\qquad B=e_{1}e^{k_{1}-1}_{0}\cdots e_{1}e^{k_{d}-1}_{0}.
\]
The path $\beta(t)=1-e^{2\pi it}$ for $0\leq t\leq1$ starts at $0$,
circles $1$ once counterclockwise, and returns to $0$. With the
normalization of \cite[Definition 2]{HiroseRS}, we have 
\[
\zeta^{\mathrm{RS}}(l_{1},\ldots,l_{r})=\frac{(-1)^{r}}{2\pi i}I_{\beta}(A),\qquad\zeta^{\mathrm{RS}}(\varnothing)=1.
\]

Since $B$ contains $e_{1}$, \Cref{thm:simple} with $p=q=0$ gives
$I_{\beta}(S(A;B))=0$. Reading the subscripts of the $k_{j}$ modulo
$d$, we obtain
\[
\begin{aligned}0={} & \sum^{d}_{j=1}\zeta^{\mathrm{RS}}\bigl(k_{j+1},\ldots,k_{j+d-1},k_{j}+1,l_{1},\ldots,l_{r}\bigr)\\
 & {}+\sum^{d}_{j=1}\zeta^{\mathrm{RS}}\bigl(l_{1},\ldots,l_{r},k_{j}+1,k_{j+1},\ldots,k_{j+d-1}\bigr)\\
 & {}+\sum^{r}_{i=1}\sum^{d}_{j=1}\left(\sum^{l_{i}-1}_{h=1}-\sum^{k_{j}-1}_{h=1}\right)\zeta^{\mathrm{RS}}\bigl(l_{1},\ldots,l_{i-1},h+1,k_{j+1},\ldots,k_{j+d-1},l_{i}+k_{j}-h,l_{i+1},\ldots,l_{r}\bigr)\\
 & {}+\sum^{r}_{i=1}\sum^{d}_{j=1}\sum^{l_{i}-1}_{h=1}\zeta^{\mathrm{RS}}\bigl(l_{1},\ldots,l_{i-1},h,k_{j},\ldots,k_{j+d-1},l_{i}+1-h,l_{i+1},\ldots,l_{r}\bigr)\\
 & {}+\sum^{d}_{j=1}\zeta^{\mathrm{RS}}\bigl(l_{1},\ldots,l_{r},1,k_{j},\ldots,k_{j+d-1}\bigr)\\
 & {}-\sum^{r}_{i=0}\sum^{d}_{j=1}\sum^{k_{j}-1}_{h=1}\zeta^{\mathrm{RS}}\bigl(l_{1},\ldots,l_{i},h,k_{j+1},\ldots,k_{j+d-1},k_{j}+1-h,l_{i+1},\ldots,l_{r}\bigr).
\end{aligned}
\]

When $r=0$, we have $A=e_{0}e_{1}e_{0}$, and the identity reduces
to the cyclic sum formula for refined symmetric multiple zeta values
\[
\begin{aligned} & \sum^{d}_{j=1}\Bigl(\zeta^{\mathrm{RS}}(k_{j+1},\ldots,k_{j+d-1},k_{j}+1)+\zeta^{\mathrm{RS}}(k_{j}+1,k_{j+1},\ldots,k_{j+d-1})\\
 & \hspace{4em}{}+\zeta^{\mathrm{RS}}(1,k_{j},\ldots,k_{j+d-1})\Bigr)\\
 & \qquad=\sum^{d}_{j=1}\sum^{k_{j}-1}_{h=1}\zeta^{\mathrm{RS}}(h,k_{j+1},\ldots,k_{j+d-1},k_{j}+1-h).
\end{aligned}
\]
This is the $t=0$ case of \cite[Corollary 5.8]{TakeyamaTasaka},
with $\xi(k_{d},\ldots,k_{1})=\zeta^{\mathrm{RS}}(k_{1},\ldots,k_{d})$
as in \cite[Remark 13]{HiroseRS}.
\end{example}

\subsection{Iterated integrals on loops}

Throughout this paper, a loop in $X\subseteq\mathbb{C}$ is a continuous,
piecewise $C^{1}$ map $\ell\colon\mathbb{R}/\mathbb{Z}\to X$. As
for paths, we take one-sided derivatives at the endpoints of each
arc of a finite partition of the parameter circle.
\begin{defn}[Iterated integral on a loop]
\label{def:cyclic-loop} For a word $B=e_{b_{1}}\cdots e_{b_{m}}$
with $m\ge1$ and a loop $\ell$ in $\mathbb{C}\setminus\{b_{1},\ldots,b_{m}\}$,
define
\[
\Phi_{\ell}(B)=\int_{\substack{0\le u_{1}<1\\
u_{1}<\cdots<u_{m}<u_{1}+1
}
}\prod^{m}_{j=1}\frac{\mathrm{d}\ell(u_{j})}{\ell(u_{j})-b_{j}}.
\]
For a path $c\colon[0,1]\to\mathbb{C}\setminus\{b_{1},\ldots,b_{m}\}$
with $c(0)=c(1)$, we also write $\Phi_{c}(B)$ for the iterated integral
along the induced loop $u+\mathbb{Z}\mapsto c(u)$ for $0\leq u\leq1$.
\end{defn}

For a path $c$ as above with $c(0)=c(1)=p$, we have 
\[
\Phi_{c}(B)=\sum_{\rho\in\mathbb{Z}/m\mathbb{Z}}I_{c}(p;B^{\rho};p).
\]
In particular, $\Phi_{c}(B^{\rho})=\Phi_{c}(B)$ for every $\rho$.
For fixed $B$, $\Phi_{\ell}(B)$ depends only on the free homotopy
class of $\ell$ in $\mathbb{C}\setminus\{b_{1},\ldots,b_{m}\}$.

\subsection{The sandwiched cyclic sum formula for paths with self-intersections}

\begin{figure}[H]
\centering
\begin{tikzpicture}[x=1cm,y=1cm,
    traced/.style={black,line width=.95pt,line cap=round,line join=round},
    guide/.style={black!40,line width=.62pt,dash pattern=on 2.1pt off 2.7pt,line cap=round},
    direction/.style 2 args={postaction={decorate},decoration={markings,
      mark=at position #1 with {\arrow{Stealth[length=3.0mm,width=1.95mm]}},
      mark=at position #2 with {\arrow{Stealth[length=3.0mm,width=1.95mm]}}}},
    endpoint/.style={circle,inner sep=0pt,minimum size=3.35pt,draw,line width=.65pt,fill=white},
    annotation/.style={inner sep=1pt}]
  \begin{scope}
    \draw[guide] (0,0)
      .. controls (.63,0) and (1.56,-.08) .. (1.77,-.80)
      .. controls (1.98,-1.52) and (1.30,-2.07) .. (.58,-1.91)
      .. controls (-.14,-1.75) and (-.52,-.75) .. (0,0);
    \draw[traced,direction={.40}{.74}] (-2.65,.05) .. controls (-2.00,.42) and (-.63,0) .. (0,0)
      .. controls (.52,.75) and (1.12,1.16) .. (1.84,1.17);
    \node[endpoint] at (-2.65,.05) {};
    \node[endpoint] at (1.84,1.17) {};
    \fill (0,0) circle[radius=1.5pt];
    \node[annotation,anchor=south] at (-2.58,.21) {$\gamma(0)$};
    \node[annotation,anchor=west] at (1.96,1.17) {$\gamma(1)$};
    \node[annotation] at (0,-2.49) {$\displaystyle\gamma_{\widehat{[s,t]}}$};
  \end{scope}
  \begin{scope}[xshift=6.30cm]
    \draw[guide] (-2.65,.05) .. controls (-2.00,.42) and (-.63,0) .. (0,0)
      .. controls (.52,.75) and (1.12,1.16) .. (1.84,1.17);
    \draw[traced,direction={.17}{.64}] (0,0)
      .. controls (.63,0) and (1.56,-.08) .. (1.77,-.80)
      .. controls (1.98,-1.52) and (1.30,-2.07) .. (.58,-1.91)
      .. controls (-.14,-1.75) and (-.52,-.75) .. (0,0);
    \node[endpoint,draw=black!40] at (-2.65,.05) {};
    \node[endpoint,draw=black!40] at (1.84,1.17) {};
    \fill (0,0) circle[radius=1.5pt];
    \node[annotation] at (0,-2.49) {$\displaystyle\gamma_{[s,t]}$};
  \end{scope}
\end{tikzpicture}

\caption{The solid curve shows $\gamma_{\widehat{[s,t]}}$ on the left and
$\gamma_{[s,t]}$ on the right. The black dot marks $\gamma(s)=\gamma(t)$.\label{fig:crossing-subpaths}}
\end{figure}
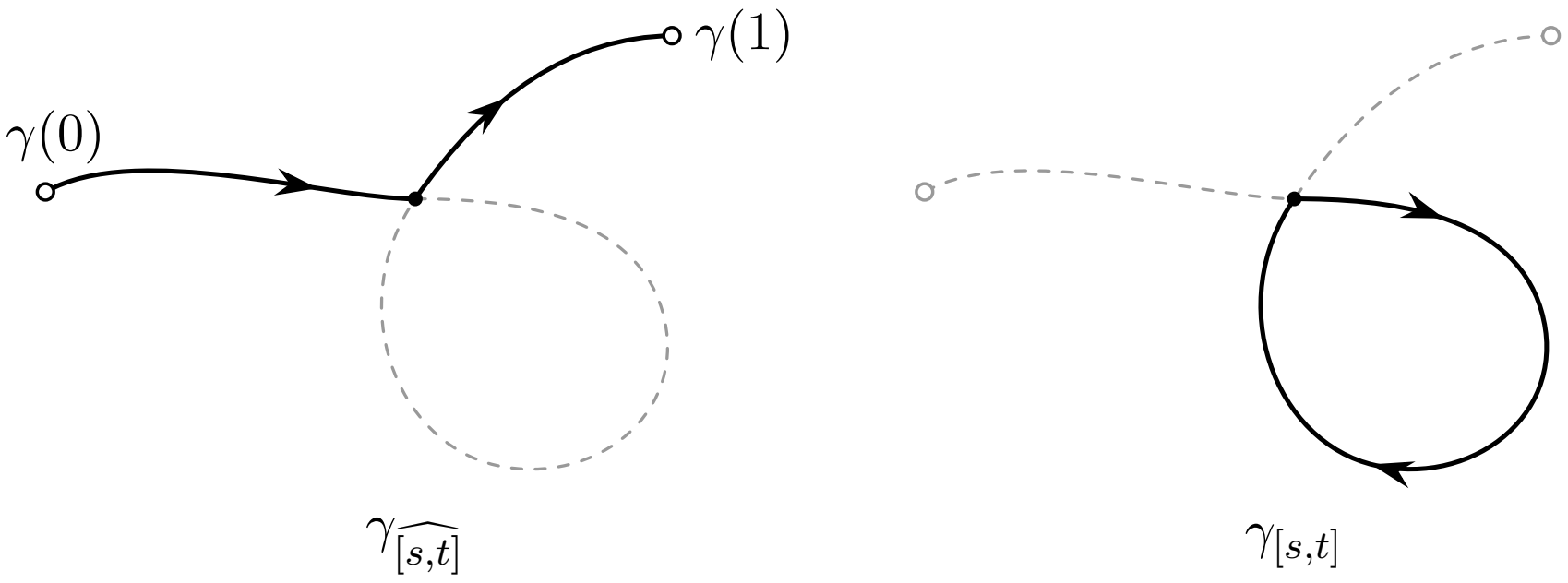

For a path $\gamma\colon[0,1]\to\mathbb{C}$ and $0\le s\le t\le1$
set $\gamma_{[s,t]}(u)=\gamma(s+(t-s)u)$ for $0\leq u\leq1$. We
use $*$ for path concatenation. Put 
\[
\mathcal{X}_{\mathrm{id}}(\gamma)=\{(s,t)\mid0<s<t<1,\ \gamma(s)=\gamma(t)\}.
\]
 At an ordinary crossing $(s,t)\in\mathcal{X}_{\mathrm{id}}(\gamma)$,
the subpath $\gamma_{[s,t]}$ is closed. Write 
\[
\gamma_{\widehat{[s,t]}}=\gamma_{[0,s]}*\gamma_{[t,1]}
\]
for the path obtained by omitting this subpath and joining the remaining
arcs at $\gamma(s)=\gamma(t)$ (see \Cref{fig:crossing-subpaths}).

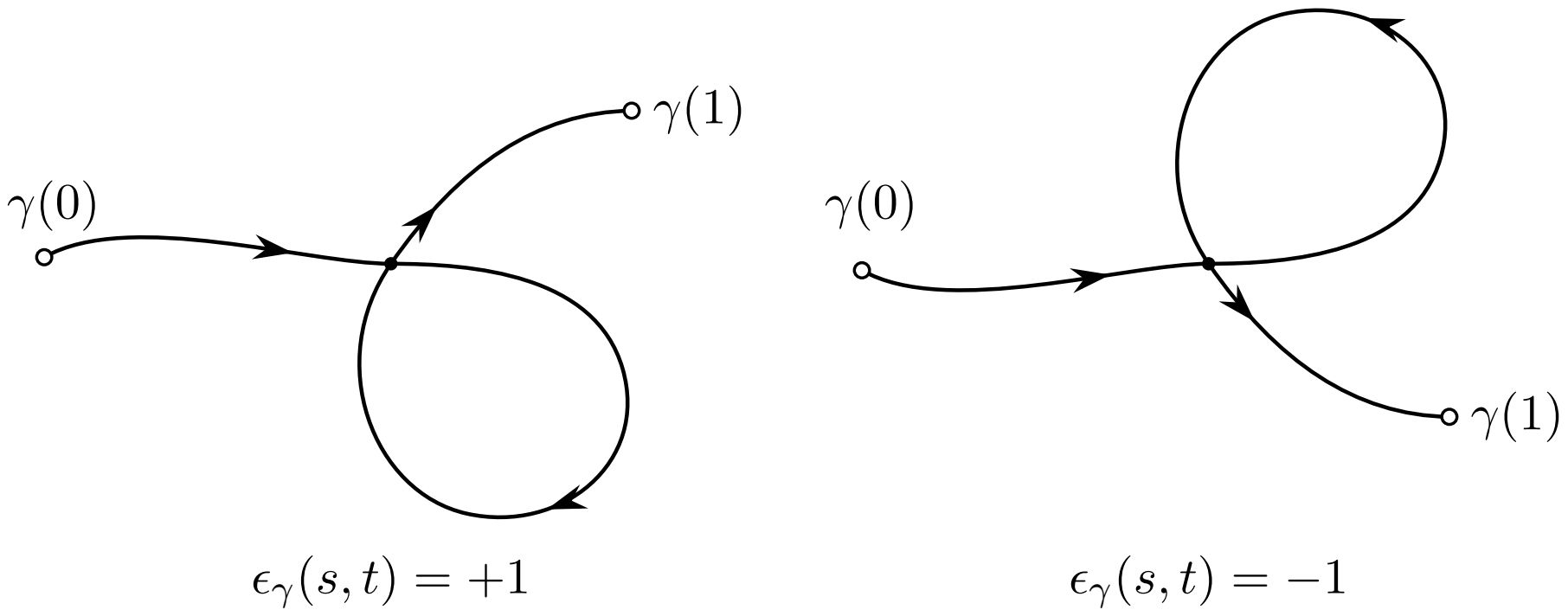
\begin{figure}[H]
\centering
\begin{tikzpicture}[
    x=1cm,y=1cm,
    oriented/.style={line width=.85pt,line cap=round,line join=round,
      postaction={decorate},decoration={markings,
      mark=at position .17 with {\arrow{Stealth[length=3mm,width=1.9mm]}},
      mark=at position .54 with {\arrow{Stealth[length=3mm,width=1.9mm]}},
      mark=at position .85 with {\arrow{Stealth[length=3mm,width=1.9mm]}}}},
    lab/.style={inner sep=1pt}, endpoint/.style={draw,line width=.65pt,fill=white,
      circle,inner sep=0pt,minimum size=3.3pt}]
  \foreach \offset/\orientation/\crossingsign in {0/1/+1,6.25/-1/-1} {
    \begin{scope}[xshift=\offset cm]
      \begin{scope}[yscale=\orientation]
        \draw[oriented]
          (-2.65,.05) .. controls (-2.00,.42) and (-.63,0) .. (0,0)
          .. controls (.63,0) and (1.56,-.08) .. (1.77,-.80)
          .. controls (1.98,-1.52) and (1.30,-2.07) .. (.58,-1.91)
          .. controls (-.14,-1.75) and (-.52,-.75) .. (0,0)
          .. controls (.52,.75) and (1.12,1.16) .. (1.84,1.17);
        \node[endpoint] at (-2.65,.05) {};
        \node[endpoint] at (1.84,1.17) {};
        \fill (0,0) circle[radius=1.45pt];
        \node[lab,anchor=west] at (1.96,1.17) {$\gamma(1)$};
      \end{scope}
      \node[lab,anchor=south] at (-2.58,.21) {$\gamma(0)$};
      \node[lab] at (0,-2.43) {$\epsilon_{\gamma}(s,t)=\crossingsign$};
    \end{scope}
  }
\end{tikzpicture}

\caption{The sign of a transverse self-intersection. In each panel the path
first passes through the marked point at time $s$ and returns to
it at time $t>s$.\label{fig:crossing-signs}}
\end{figure}

A crossing $(s,t)$ is transverse if both times lie on smooth pieces
of $\gamma$ and $\det_{\mathbb{R}}(\gamma'(s),\gamma'(t))\ne0$.
Its sign is 
\[
\epsilon_{\gamma}(s,t)=\operatorname{sgn}\det_{\mathbb{R}}(\gamma'(s),\gamma'(t)),\qquad\det_{\mathbb{R}}(v,w)=\operatorname{Im}(\bar{v}w).
\]
\Cref{fig:crossing-signs} illustrates the two possible signs.

\begin{thm}[Sandwiched cyclic sum formula with self-intersections]
\label{thm:ordinary}Fix $p,q\in\Sigma\subseteq\mathbb{C}$. Let
$\gamma$ be a $\Sigma$-admissible path from $p$ to $q$ with finitely
many interior self-intersections, all transverse.

Let $A\in\mathcal{A}^{p,q}_{\Sigma}$. If $p=q$, assume that the
coefficient of $e_{p}e_{p}$ in $A$ is zero. For every word $B\in\mathcal{A}_{\Sigma}$
of length $m\ge1$, we have $S(A;B)\in\mathcal{A}^{p,q}_{\Sigma}$
and
\begin{equation}
\begin{aligned}I_{\gamma}(S(A;B))= & 2\pi i\sum_{(s,t)\in\mathcal{X}_{\mathrm{id}}(\gamma)}\epsilon_{\gamma}(s,t)\,I_{\gamma_{\widehat{[s,t]}}}(A)\,\Phi_{\gamma_{[s,t]}}(B)\\
 & +m\zeta(m+1)\,I_{\gamma}(A)\left((-1)^{m}\mathbf{1}_{\{B=e^{m}_{q}\}}-\mathbf{1}_{\{B=e^{m}_{p}\}}\right).
\end{aligned}
\label{eq:ordinary}
\end{equation}
\end{thm}

\begin{rem}
The self-intersection term in \eqref{eq:ordinary} has a natural interpretation
in terms of the coaction of Kawazumi and Kuno \cite[(3.2.2)]{KK}.
Let $\gamma$ be an immersed path between distinct boundary points
of an oriented surface, and suppose that all its self-intersections
are transverse double points. Then their coaction is given in our
notation by
\[
\mu([\gamma])=-\sum_{(s,t)\in\mathcal{X}_{\mathrm{id}}(\gamma)}\epsilon_{\gamma}(s,t)\,[\gamma_{\widehat{[s,t]}}]\otimes\lvert\gamma_{[s,t]}\rvert'.
\]
Here $[\eta]$ denotes the homotopy class of a path relative to its
endpoints, and $\lvert\ell\rvert'$ denotes the free homotopy class
of a loop, with the class of a contractible loop set equal to zero.

In our setting, the first term on the right-hand side of \eqref{eq:ordinary}
is obtained by applying the same cutting rule at the interior crossings
of $\gamma$, evaluating the two factors by
\[
[\eta]\longmapsto I_{\eta}(A),\qquad\lvert\ell\rvert'\longmapsto\Phi_{\ell}(B),
\]
respectively, and multiplying by $-2\pi i$. The second evaluation
is well defined since $\Phi_{\ell}(B)$ is invariant under free homotopy
and vanishes on contractible loops. The term involving $\zeta(m+1)$
arises from the endpoint contributions, as explained in \Cref{subsec:endpoints}.
\end{rem}

The sandwiched cyclic sum formula and its connection with iterated
integrals on loops were presented by the first author at the Brin
Mathematics Research Center in September 2023. Subsequently, Alekseev,
Naef and Ren \cite[Theorem 4.1]{ANR} obtained a closely related formula
for the reduced KKS coaction on regularized holonomies of the KZ equation.
We expect that \Cref{thm:ordinary} can also be deduced from their
results by passing from the reduced coaction to the full coaction
and comparing coefficients.

Our formulation in terms of sandwiched cyclic insertion gives explicit
relations among iterated integrals and recovers both the classical
cyclic sum formula and the derivation relations for $n\geq2$ as special
cases. In the next subsection, we introduce a twisted version of the
formula, for which we give a direct proof using Stokes' theorem in
\Cref{sec:proof}.

\subsection{The twisted sandwiched cyclic sum formula}

Let $g(z)=\lambda_{g}z+\beta_{g}$ be a complex affine map of finite
order $N(g)$, the least positive integer with $g^{N(g)}=\mathrm{id}$.
It acts on words by the automorphism $g_{*}(e_{a})=e_{g(a)}$ of $\mathcal{A}_{\mathbb{C}}$.
\begin{defn}[Twisted rotation and twisted sandwiched cyclic sum]
\label{def:twist} Fix $g$ and a nonempty word $B=e_{b_{1}}\cdots e_{b_{m}}$,
with $m=|B|$. Extend the labels by $b_{i+m}=g(b_{i})$ for $i\in\mathbb{Z}$.
Since $g^{N(g)}=\mathrm{id}$, the labels are indexed by $\rho\in\mathbb{Z}/(N(g)m)\mathbb{Z}$.
Put 
\[
B^{\rho}_{g}=e_{b_{\rho+1}}\cdots e_{b_{\rho+m}},\qquad\widetilde{B^{\rho}_{g}}=e_{b_{\rho}}\cdots e_{b_{\rho+m}}.
\]
For $A=e_{a_{0}}\cdots e_{a_{k+1}}$ define 
\begin{equation}
S_{g}(A;B)=\sum_{\rho\in\mathbb{Z}/(N(g)m)\mathbb{Z}}\left(\sum_{A=A'e_{a}A''}A'e_{a}B^{\rho}_{g}\,g_{*}(e_{a}A'')-\sum_{\substack{A=A'A''\\
A',A''\ne1
}
}A'\widetilde{B^{\rho}_{g}}\,g_{*}(A'')\right).\label{eq:twist}
\end{equation}
The factorizations range over the same letter positions and gaps as
in \eqref{eq:S}. Extend the operation by bilinearity. In particular
$S_{\mathrm{id}}=S$. 
\end{defn}

\begin{defn}[Iterated integrals on $g$-loops]
\label{def:loop} Fix $g$. A $g$-loop is a continuous map $\ell\colon\mathbb{R}\to\mathbb{C}$
whose restriction to $[0,1]$ is a piecewise $C^{1}$ path and which
satisfies $\ell(u+1)=g(\ell(u))$ for all $u\in\mathbb{R}$. Given
$B=e_{b_{1}}\cdots e_{b_{m}}$ such that $\ell(\mathbb{R})\cap\{b_{1},\ldots,b_{m}\}=\varnothing$,
set 
\begin{equation}
\Phi^{g}_{\ell}(B)=\int_{\substack{0\le u_{1}<N(g)\\
u_{1}<\cdots<u_{m}<u_{1}+1
}
}\prod^{m}_{j=1}\frac{\,\mathrm{d}\ell(u_{j})}{\ell(u_{j})-b_{j}}.\label{eq:loop}
\end{equation}
The parameter $u_{1}$ ranges over a full period of length $N(g)$.
The remaining parameters lie between $u_{1}$ and $u_{1}+1$. For
a path $c\colon[0,1]\to\mathbb{C}$ with $c(1)=g(c(0))$, its unique
extension to a $g$-loop is given by 
\[
\ell(r+u)=g^{r}(c(u))\qquad(r\in\mathbb{Z},\ 0\leq u<1).
\]
When $\ell(\mathbb{R})\cap\{b_{1},\ldots,b_{m}\}=\varnothing$, we
write $\Phi^{g}_{c}(B)=\Phi^{g}_{\ell}(B)$. For $g=\mathrm{id}$,
the periodic map $\ell$ induces a loop on $\mathbb{R}/\mathbb{Z}$,
and $\Phi^{\mathrm{id}}_{\ell}(B)=\Phi_{\ell}(B)$ as in \Cref{def:cyclic-loop}.
\end{defn}

For a path $c$ as above with $c(0)=p$, we have
\begin{equation}
\Phi^{g}_{c}(B)=\sum_{\rho\in\mathbb{Z}/(N(g)m)\mathbb{Z}}I_{c}(p;B^{\rho}_{g};g(p)).\label{eq:twisted-loop-sum}
\end{equation}
This follows by partitioning the domain of integration according to
the integer parts of $u_{1},\ldots,u_{m}$. In particular, $\Phi^{g}_{c}(B^{\rho}_{g})=\Phi^{g}_{c}(B)$
for every $\rho$.
\begin{defn}[Twisted crossings]
\label{def:cross} Fix $g$ and a path $\gamma\colon[0,1]\to\mathbb{C}$.
The set of twisted crossings of $\gamma$ with respect to $g$ is
\[
\mathcal{X}_{g}(\gamma)=\{(s,t)\mid0<s<t<1,\ g(\gamma(s))=\gamma(t)\}.
\]
At $(s,t)\in\mathcal{X}_{g}(\gamma)$, the subpath $\gamma_{[s,t]}$
runs from $\gamma(s)$ to $g(\gamma(s))$ and thus extends uniquely
to a $g$-loop. Over one period of length $N(g)$, this loop traverses
the arcs $g^{r}\circ\gamma_{[s,t]}$ in order for $r=0,\ldots,N(g)-1$.
For the complementary path, set
\[
\gamma^{g}_{\widehat{[s,t]}}=\gamma_{[0,s]}*(g^{-1}\circ\gamma_{[t,1]}).
\]
The two arcs join because $g^{-1}(\gamma(t))=\gamma(s)$. A crossing
$(s,t)$ is transverse if both times lie on smooth pieces of $\gamma$
and $\det_{\mathbb{R}}\bigl((g\circ\gamma)'(s),\gamma'(t)\bigr)\ne0$.
Its sign is
\[
\epsilon^{g}_{\gamma}(s,t)=\operatorname{sgn}\det_{\mathbb{R}}\bigl((g\circ\gamma)'(s),\gamma'(t)\bigr).
\]
Both tangent vectors are based at $\gamma(t)$.
\end{defn}

\begin{thm}[Twisted sandwiched cyclic sum formula]
\label{thm:main}Fix $p,q\in\Sigma\subseteq\mathbb{C}$, and let
$g$ be a complex affine map of finite order such that $g(\Sigma)=\Sigma$.
Let $\gamma$ be a $\Sigma$-admissible path from $p$ to $g(q)$
with finitely many interior $g$-twisted crossings, all transverse.
If $g\ne\mathrm{id}$, assume that $\gamma$ avoids the fixed point
of $g$.

Let $A\in\mathcal{A}^{p,q}_{\Sigma}$. If $p=q$, assume that the
coefficient of $e_{p}e_{p}$ in $A$ is zero. For every word $B\in\mathcal{A}_{\Sigma}$
of length $m\ge1$, we have $S_{g}(A;B)\in\mathcal{A}^{p,g(q)}_{\Sigma}$
and
\begin{equation}
\begin{aligned}I_{\gamma}(S_{g}(A;B))= & 2\pi i\sum_{(s,t)\in\mathcal{X}_{g}(\gamma)}\epsilon^{g}_{\gamma}(s,t)\,I_{\gamma^{g}_{\widehat{[s,t]}}}(A)\,\Phi^{g}_{\gamma_{[s,t]}}(B)\\
 & +m\zeta(m+1)\begin{cases}
I_{\gamma}(A)\left((-1)^{m}\mathbf{1}_{\{B=e^{m}_{q}\}}-\mathbf{1}_{\{B=e^{m}_{p}\}}\right), & g=\mathrm{id},\\
0, & g\ne\mathrm{id}.
\end{cases}
\end{aligned}
\label{eq:main}
\end{equation}
\end{thm}

For $\Sigma=\{0,1\}$, the only nontrivial choice of $g$ in \Cref{thm:main}
is the involution $g(z)=1-z$. Taking $p=q=0$ and slightly deforming
$\mathrm{dch}$ into the upper half-plane, we obtain the following
twisted analogue of \Cref{thm:mzv}.
\begin{thm}[Twisted sandwiched cyclic sum formula for MZVs]
\label{thm:binarytw}Let $\sigma(z)=1-z$, $A=e_{0}e_{a_{1}}\cdots e_{a_{k}}e_{0}\in\mathcal{A}^{0,0}_{\{0,1\}}$
with $k\ge1$. For every nonempty binary word $B$ in $e_{0},e_{1}$,
\[
\begin{aligned}S_{\sigma}(A;B) & \in\mathcal{A}^{0,1}_{\{0,1\}},\\
I_{\mathrm{dch}}\bigl(S_{\sigma}(A;B)\bigr) & =0.
\end{aligned}
\]
\end{thm}

\begin{rem}[Block shuffle identities]
\label{rem:block-shuffle}\Cref{thm:mzv,thm:binarytw} together recover
the real-valued version of the block shuffle identity \cite[Theorem 9]{HS}
for admissible block words when one factor consists of a single block.

More precisely, let $\bshuffle$ denote the block shuffle product
of \cite{HS}, and let $w$ denote the map of \cite[Definition 28]{HS}
that sends a block word $u=x_{\ell_{1}}\cdots x_{\ell_{r}}$ to the
word in $e_{0},e_{1}$ that starts with $e_{0}$ and whose maximal
alternating blocks have lengths $\ell_{1},\ldots,\ell_{r}$ (see Charlton
\cite{Charlton}). We call $u$ \emph{admissible} if $\ell_{1},\ell_{r}\ge2$
and define its parity to be that of $\sum^{r}_{i=1}(\ell_{i}-1)$.
For $k\ge1$ and any admissible block word $u$, we have
\[
\begin{aligned}w(x_{2k+1}\bshuffle u) & =\frac{1}{k}S(w(u);(e_{0}e_{1})^{k}),\\
w(x_{2k}\bshuffle u) & =\frac{1}{2k-1}S_{\sigma}(w(u);(e_{0}e_{1})^{k-1}e_{0}).
\end{aligned}
\]
Thus, for $m\ge1$ and any admissible block word $u$ of parity opposite
to that of $x_{m+1}$, we obtain
\[
I_{\mathrm{dch}}\bigl(w(x_{m+1}\bshuffle u)\bigr)=0.
\]

More generally, for the multivariable block shuffle product $\mbshuffle$
of \cite[Definition 22]{HS}, we have
\[
\begin{aligned}x_{2k+1}\mbshuffle A & =\frac{1}{k}S(A;(e_{0}e_{1})^{k}),\\
x_{2k}\mbshuffle A & =\frac{1}{2k-1}S_{\sigma}(A;(e_{0}e_{1})^{k-1}e_{0})
\end{aligned}
\]
for every word $A\in\mathcal{A}_{\mathbb{C}}$ of length at least
two. Consequently, for $m\ge1$, under the assumptions of \Cref{thm:main}
with $g=\sigma^{m}$, $\{0,1\}\subseteq\Sigma$, and $\mathcal{X}_{g}(\gamma)=\varnothing$,
we obtain
\[
I_{\gamma}(x_{m+1}\mbshuffle A)=0.
\]
This is the case of the multivariable block shuffle identity \cite[Theorem 42]{HS}
in which the first factor consists of a single block.
\end{rem}

\subsection{The generalized Hoffman relation\label{subsec:hoffman-paths}}

We return to the derivation relations of Ihara, Kaneko and Zagier
\cite[\S6]{IKZ}. As observed after \Cref{thm:mzv}, taking $B=(e_{0}-e_{1})^{n-1}$
in the sandwiched cyclic sum formula gives the derivation relation
for $\partial_{n}$ whenever $n\geq2$. For $n=1$, however, this
specialization gives the empty word, which is excluded from the definition
of $S$.

To complement the sandwiched cyclic sum formula, we extend the remaining
case $n=1$, known as Hoffman's relation \cite[Theorem 5.1]{Hoffman},
to arbitrary sets of poles and to paths with self-intersections.
\begin{defn}
\label{def:hoffman-paths}Fix distinct elements $p,q\in\Sigma$. Let
$H_{p,q}$ be the derivation of $\mathcal{A}_{\Sigma}$ defined by
\[
H_{p,q}(e_{a})=e^{2}_{a}-e_{a}e_{p}-e_{q}e_{a}\qquad(a\in\Sigma).
\]
\end{defn}

Since $H_{0,1}(e_{0})=H_{0,1}(e_{1})=-e_{1}e_{0}$, the restriction
of $H_{0,1}$ to $\mathcal{A}_{\{0,1\}}$ coincides with $\partial_{1}$.
\begin{thm}[Generalized Hoffman relation for paths with self-intersections]
\label{thm:hoffman-paths}Let $p,q\in\Sigma$ be distinct and let
$\gamma$ be a $\Sigma$-admissible path from $p$ to $q$ with finitely
many interior self-intersections, all transverse. For every word $W$
such that $A=e_{p}We_{q}\in\mathcal{A}^{p,q}_{\Sigma}$, we have $e_{p}H_{p,q}(W)e_{q}\in\mathcal{A}^{p,q}_{\Sigma}$
and 
\begin{equation}
I_{\gamma}(p;H_{p,q}(W);q)=2\pi i\sum_{(s,t)\in\mathcal{X}_{\mathrm{id}}(\gamma)}\epsilon_{\gamma}(s,t)\bigl(I_{\gamma_{\widehat{[s,t]}}}(A)-I_{\gamma}(A)\bigr).\label{eq:hoffman-paths}
\end{equation}
 In particular, if $\gamma$ is injective, then 
\[
I_{\gamma}(p;H_{p,q}(W);q)=0.
\]
\end{thm}

We prove \Cref{thm:hoffman-paths} in \Cref{subsec:hoffman-proof}.
The case $\gamma=\mathrm{dch}$ will be used in \Cref{sec:full-variable}.

\section{Proof of the twisted sandwiched cyclic sum formula\label{sec:proof}}

In this section we prove \Cref{thm:main} and use its notation throughout.
Write
\[
A=e_{p}We_{q},\qquad B=e_{b_{1}}\cdots e_{b_{m}},
\]
where $W$ is a possibly empty word and $m\ge1$.

In \cref{subsec:regularproof} we prove the theorem under the additional
assumption
\begin{equation}
p\neq q,\qquad\{p,g(q)\}\cap\{b_{j}\mid j\in\mathbb{Z}\}=\varnothing.\label{eq:b-endpoint-condition}
\end{equation}
In \cref{subsec:endpoints} we deduce the general case by a limiting
argument.

\subsection{The case without endpoint poles\label{subsec:regularproof}}

Let 
\[
\Delta=\{(s,t)\,\mid0\leq s\leq t\leq1\}.
\]

\begin{defn}[The two factors on the triangle]
\label{def:triangle} For $(s,t)\in\Delta$ and a word $U$, write
\[
I_{[s,t]}(U)=I_{\gamma_{[s,t]}}(\gamma(s);U;\gamma(t))
\]
whenever the integral is defined. Put
\begin{align*}
J(s,t) & =\sum_{W=UV}I_{[0,s]}(U)I_{[t,1]}(g_{*}V),\\
K(s,t) & =\sum_{\rho}I_{[s,t]}(B^{\rho}_{g}),\\
H(s,t) & =J(s,t)K(s,t),\\
h(s,t) & =\gamma(t)-g(\gamma(s)),\\
\alpha & =H(s,t)\frac{\mathrm{d}h(s,t)}{h(s,t)}.
\end{align*}
\end{defn}

We orient $\Delta$ by $\mathrm{d}s\wedge\mathrm{d}t$. For sufficiently
small $\epsilon>0$, let $\Delta_{\epsilon}$ be the region obtained
from $\Delta$ by removing the open disk of radius $\epsilon$ centered
at each point of $\mathcal{X}_{g}(\gamma)$. Write $\partial\Delta_{\epsilon}=\partial\Delta\sqcup\partial_{\mathrm{in}}\Delta_{\epsilon}$,
where $\partial_{\mathrm{in}}\Delta_{\epsilon}$ is the union of the
boundary circles of the removed disks, each oriented clockwise. 
\begin{lem}
\label{lem:triangle-integral}Under the assumption \eqref{eq:b-endpoint-condition},
we have
\[
\int_{\Delta}\mathrm{d}\alpha=I_{\gamma}\!\left(p;\sum_{\rho\in\mathbb{Z}/(N(g)m)\mathbb{Z}}\left(\sum_{W=Ue_{a}V}Ue_{a}B^{\rho}_{g}\,g_{*}(e_{a}V)-\sum_{W=UV}U\widetilde{B^{\rho}_{g}}\,g_{*}V\right);g(q)\right).
\]
\end{lem}

\begin{proof}
We have
\[
\begin{aligned}\mathrm{d}J(s,t) & =\sum_{W=Ue_{a}V}I_{[0,s]}(U)I_{[t,1]}(g_{*}V)\,\mathrm{d}\log\frac{\gamma(s)-a}{\gamma(t)-g(a)},\\
\mathrm{d}K(s,t) & =-\sum_{\rho}I_{[s,t]}\!\left(e_{b_{\rho+1}}\cdots e_{b_{\rho+m-1}}\right)\,\mathrm{d}\log\frac{\gamma(s)-b_{\rho}}{\gamma(t)-g(b_{\rho})}.
\end{aligned}
\]
Since $g$ is affine and $h(s,t)=\gamma(t)-g(\gamma(s))$,
\[
\mathrm{d}\log\frac{\gamma(s)-c}{\gamma(t)-g(c)}\wedge\frac{\mathrm{d}h(s,t)}{h(s,t)}=\frac{\mathrm{d}\gamma(s)}{\gamma(s)-c}\wedge\frac{\mathrm{d}\gamma(t)}{\gamma(t)-g(c)}.
\]
Applying this identity with $c=a$ and $c=b_{\rho}$, respectively,
gives
\[
\begin{aligned}\int_{\Delta}K(s,t)\,\mathrm{d}J(s,t)\wedge\frac{\mathrm{d}h(s,t)}{h(s,t)} & =\sum_{\rho}\sum_{W=Ue_{a}V}I_{\gamma}\!\left(p;Ue_{a}B^{\rho}_{g}\,g_{*}(e_{a}V);g(q)\right),\\
\int_{\Delta}J(s,t)\,\mathrm{d}K(s,t)\wedge\frac{\mathrm{d}h(s,t)}{h(s,t)} & =-\sum_{\rho}\sum_{W=UV}I_{\gamma}\!\left(p;U\widetilde{B^{\rho}_{g}}\,g_{*}V;g(q)\right)
\end{aligned}
\]
by the definition of $I_{\gamma}$. Adding the two identities gives
the assertion.
\end{proof}

\begin{lem}
\label{lem:outer-boundary}Under the assumption \eqref{eq:b-endpoint-condition},
we have
\[
\int_{\partial\Delta}\alpha=-I_{\gamma}\!\left(\sum_{\rho\in\mathbb{Z}/(N(g)m)\mathbb{Z}}\sum_{\substack{A=A'e_{a}A''\\
\text{\ensuremath{A'=1} or \ensuremath{A''=1}}
}
}A'e_{a}B^{\rho}_{g}\,g_{*}(e_{a}A'')\right)
\]
\end{lem}

\begin{proof}
With the induced boundary orientations,
\[
\begin{aligned}\int_{s=0}\alpha & =\int^{0}_{1}I_{[t,1]}(g_{*}W)K(0,t)\,\frac{\mathrm{d}\gamma(t)}{\gamma(t)-g(p)}=-\sum_{\rho}I_{\gamma}\!\left(e_{p}B^{\rho}_{g}\,g_{*}(A)\right),\\
\int_{t=1}\alpha & =\int^{0}_{1}I_{[0,s]}(W)K(s,1)\,\frac{\mathrm{d}\gamma(s)}{\gamma(s)-q}=-\sum_{\rho}I_{\gamma}\!\left(AB^{\rho}_{g}e_{g(q)}\right).
\end{aligned}
\]
These are the terms with $A'=1$ and $A''=1$, respectively. The (limiting)
contribution from the diagonal $s=t$ vanishes.
\end{proof}

\begin{lem}
\label{lem:inner-boundary}We have
\[
\lim_{\epsilon\to0}\int_{\partial_{\mathrm{in}}\Delta_{\epsilon}}\alpha=2\pi i\sum_{(s,t)\in\mathcal{X}_{g}(\gamma)}\epsilon^{g}_{\gamma}(s,t)\,I_{\gamma^{g}_{\widehat{[s,t]}}}(A)\,\Phi^{g}_{\gamma_{[s,t]}}(B).
\]
\end{lem}

\begin{proof}
Fix $(s,t)\in\mathcal{X}_{g}(\gamma)$, and let $C_{\epsilon}(s,t)$
be the circle of radius $\epsilon$ centered at $(s,t)$, oriented
clockwise. By transversality,
\[
\begin{aligned}\lim_{\epsilon\to0}\int_{C_{\epsilon}(s,t)}\alpha & =H(s,t)\lim_{\epsilon\to0}\int_{C_{\epsilon}(s,t)}\frac{\mathrm{d}h(u,v)}{h(u,v)}\\
 & =2\pi i\,\epsilon^{g}_{\gamma}(s,t)\,H(s,t)\\
 & =2\pi i\,\epsilon^{g}_{\gamma}(s,t)\,J(s,t)K(s,t).
\end{aligned}
\]
Path concatenation gives
\[
J(s,t)=\sum_{W=UV}I_{[0,s]}(U)I_{[t,1]}(g_{*}V)=I_{\gamma^{g}_{\widehat{[s,t]}}}(A).
\]
By \eqref{eq:twisted-loop-sum}, we have $K(s,t)=\Phi^{g}_{\gamma_{[s,t]}}(B)$.
Summing over $(s,t)\in\mathcal{X}_{g}(\gamma)$ proves the assertion.
\end{proof}

\begin{lem}
\label{lem:regular-case}Under the assumption \eqref{eq:b-endpoint-condition},
we have
\[
I_{\gamma}(S_{g}(A;B))=2\pi i\sum_{(s,t)\in\mathcal{X}_{g}(\gamma)}\epsilon^{g}_{\gamma}(s,t)\,I_{\gamma^{g}_{\widehat{[s,t]}}}(A)\,\Phi^{g}_{\gamma_{[s,t]}}(B).
\]
\end{lem}

\begin{proof}
The assertion follows from Stokes' theorem in the form
\[
\int_{\Delta}\mathrm{d}\alpha-\int_{\partial\Delta}\alpha=\lim_{\epsilon\to0}\int_{\partial_{\mathrm{in}}\Delta_{\epsilon}}\alpha
\]
and \Cref{lem:triangle-integral,lem:outer-boundary,lem:inner-boundary}.
\end{proof}

\subsection{The general case\label{subsec:endpoints}}

\begin{proof}[Proof of \Cref{thm:main}]
The inadmissible terms in $S_{g}(A;B)$ cancel in pairs. We deduce
\eqref{eq:main} from \Cref{lem:regular-case} by a limiting argument.

Truncate $\gamma$ at distance $\epsilon$ from each endpoint, and
denote the new endpoints by $p_{\epsilon}$ and $g(q_{\epsilon})$.
Apply \Cref{lem:regular-case} to the truncated path with $A$ replaced
by $e_{p_{\epsilon}}We_{q_{\epsilon}}$. Since all interior crossings
are retained for sufficiently small $\epsilon$, the sum over crossings
tends to the first term on the right-hand side of \eqref{eq:main}
as $\epsilon\downarrow0$.

By \eqref{eq:twist}, the only changes to the interior words arise
from the insertions at the two endpoints and are given by
\[
\begin{aligned} & B^{\rho}_{g}(e_{g(p_{\epsilon})}-e_{g(p)})g_{*}W,\\
 & W(e_{q_{\epsilon}}-e_{q})B^{\rho}_{g}.
\end{aligned}
\]

We illustrate the calculation of the first contribution in the case
$g=\mathrm{id}$ and $\gamma=\mathrm{dch}$. We need to evaluate
\[
\lim_{\epsilon\downarrow0}I(\epsilon;B^{\rho}(e_{\epsilon}-e_{0})W;1-\epsilon),
\]
where $I$ denotes integration along a straight line segment.

Let $X$ be a word in $e_{\epsilon}$ and the fixed letters $e_{a}$
with $a\notin(0,1)$, and suppose that $X$ does not begin with $e_{\epsilon}$.
The path composition formula at $\sqrt{\epsilon}$ gives
\begin{align*}
 & I(\epsilon;X;1-\epsilon)\\
 & \quad=\sum_{\substack{X=UV\\
U\in\{e_{0},e_{\epsilon}\}^{*}
}
}I(\epsilon;U;\sqrt{\epsilon})\,I(\sqrt{\epsilon};V|_{e_{\epsilon}=e_{0}};1-\epsilon)+o(1)
\end{align*}
as $\epsilon\downarrow0$. Indeed,
\begin{align*}
\int^{\sqrt{\epsilon}}_{\epsilon}\left|\frac{\mathrm{d}t}{t-a}\right| & =O(\sqrt{\epsilon})\qquad(a\ne0),\\
\int^{1-\epsilon}_{\sqrt{\epsilon}}\left(\frac{1}{t-\epsilon}-\frac{1}{t}\right)\mathrm{d}t & =O(\sqrt{\epsilon}),
\end{align*}
while the remaining integrations contribute at most powers of $\lvert\log\epsilon\rvert$.

For $X=B^{\rho}(e_{\epsilon}-e_{0})W$, the difference $e_{\epsilon}-e_{0}$
must belong to $U$ for the corresponding term to survive. Since $W$
does not begin with $e_{0}$, the only possible contribution comes
from
\[
\underbrace{e^{m}_{0}(e_{\epsilon}-e_{0})}_{U}\underbrace{W}_{V},
\]
which occurs precisely when $B=e^{m}_{0}$.

The Möbius transformation $t\mapsto\epsilon/t$ gives
\begin{align*}
I(\epsilon;e^{m}_{0}(e_{\epsilon}-e_{0});\sqrt{\epsilon}) & =-I(\sqrt{\epsilon};e_{1}e^{m}_{0};1)\\
 & \longrightarrow\zeta(m+1).
\end{align*}
Consequently,
\begin{align*}
 & \lim_{\epsilon\downarrow0}I(\epsilon;B^{\rho}(e_{\epsilon}-e_{0})W;1-\epsilon)\\
 & \qquad=\mathbf{1}_{\{B=e^{m}_{0}\}}\zeta(m+1)I_{\gamma}(A).
\end{align*}

The same local calculation applies to an arbitrary path, with the
Möbius transformation $z\mapsto(p_{\epsilon}-p)/(z-p)$. For $g\ne\mathrm{id}$,
no such contribution arises since $g(p)\ne p$. If $p=q$, a contribution
at the opposite endpoint is excluded by the nonemptiness and admissibility
of $W$.

The second contribution is obtained by path reversal. Subtracting
both contributions and summing over $\rho$ gives the correction term
\[
m\zeta(m+1)I_{\gamma}(A)\left((-1)^{m}\mathbf{1}_{\{B=e^{m}_{q}\}}-\mathbf{1}_{\{B=e^{m}_{p}\}}\right)
\]
for $g=\mathrm{id}$, and zero otherwise. This proves \eqref{eq:main}.
\end{proof}

\subsection{Proof of the generalized Hoffman relation\label{subsec:hoffman-proof}}
\begin{proof}[Proof of \Cref{thm:hoffman-paths}]
Since $p\ne q$, each term of $H_{p,q}(W)$ is admissible. We use
the notation of \Cref{subsec:regularproof} with $g=\mathrm{id}$
and $A=e_{p}We_{q}$, but take
\[
H(s,t)=J(s,t)-I_{\gamma}(A)
\]
in the definition of $\alpha$. The subtraction makes the coefficient
vanish on the diagonal, since $J(s,s)=I_{\gamma}(A)$ by path composition.
More precisely, $I_{\gamma}(A)-J(s,t)$ is the integral over configurations
with at least one integration variable in $(s,t)$.

As in \Cref{subsec:regularproof}, we apply Stokes' theorem to $\Delta_{\epsilon}$.
The (limiting) contribution from the diagonal $s=t$ vanishes.

The calculation of $\mathrm{d}J\wedge\mathrm{d}h/h$ in the proof
of \Cref{lem:triangle-integral} and integration along the two remaining
sides give 
\[
\begin{aligned}\int_{\Delta}\mathrm{d}\alpha & =\sum_{W=Ue_{a}V}I_{\gamma}(p;Ue^{2}_{a}V;q),\\
\int_{s=0}\alpha & =\sum_{W=Ue_{a}V}I_{\gamma}(p;Ue_{a}e_{p}V;q),\\
\int_{t=1}\alpha & =\sum_{W=Ue_{a}V}I_{\gamma}(p;Ue_{q}e_{a}V;q).
\end{aligned}
\]
 On $s=0$, the boundary orientation gives the factor $I_{\gamma}(A)-J(0,t)$.
Thus at least one variable precedes $t$, and splitting the integral
according to the last such variable inserts $e_{p}$ after each letter
in turn. Similarly, on $t=1$ the letter $e_{q}$ is inserted before
each letter in turn.

Consequently, $\int_{\Delta}\mathrm{d}\alpha-\int_{\partial\Delta}\alpha=I_{\gamma}(p;H_{p,q}(W);q)$.
At each crossing $(s,t)$ we have $J(s,t)=I_{\gamma_{\widehat{[s,t]}}}(A)$.
As in the proof of \Cref{lem:inner-boundary}, the clockwise circle
about $(s,t)$ therefore contributes 
\[
2\pi i\,\epsilon_{\gamma}(s,t)\bigl(I_{\gamma_{\widehat{[s,t]}}}(A)-I_{\gamma}(A)\bigr)
\]
 in the limit. Summing over the crossings gives \eqref{eq:hoffman-paths}.
\end{proof}

\section{Multiple zeta values along non-trivial paths and loops\label{sec:paths-and-loops}}

\subsection{Multiple zeta values along loops\label{subsec:loop-mzvs}}

The self-intersection term in \eqref{eq:ordinary} involves the iterated
integrals along the loops cut out at the crossings. We begin with
the case $\Sigma=\{0,1\}$ and evaluate the integrals for the three
simple loops used below.
\begin{defn}[Multiple zeta values along loops]
\label{def:loop-mzvs}Let $\ell$ be a loop in $\mathbb{C}\setminus\{0,1\}$.
For $d\geq1$ and positive integers $k_{1},\ldots,k_{d}$, define
\[
\zeta_{\ell}(k_{1},\ldots,k_{d})=(-1)^{d}\Phi_{\ell}(e_{1}e^{k_{1}-1}_{0}\cdots e_{1}e^{k_{d}-1}_{0}).
\]
\end{defn}

We allow $k_{d}=1$. By the cyclic invariance of $\Phi_{\ell}$, we
have 
\[
\zeta_{\ell}(k_{1},\ldots,k_{d})=\zeta_{\ell}(k_{2},\ldots,k_{d},k_{1}).
\]

\begin{figure}[H]
\centering
\begin{tikzpicture}[x=2.38cm,y=2.38cm,
  oriented/.style={line width=.72pt,postaction={decorate},
  decoration={markings,mark=at position .14 with {\arrow{Stealth[length=2.45mm]}},
  mark=at position .64 with {\arrow{Stealth[length=2.45mm]}}}}]
\draw[oriented] (.42,0) arc[start angle=0,end angle=360,radius=.42];
\draw[oriented] (.58,0) arc[start angle=180,end angle=540,radius=.42];
\draw[oriented] (1.84,0) arc[start angle=0,end angle=-360,x radius=1.34,y radius=.81];
\node at (-.64,0) {$\ell_0$};
\node at (1.64,0) {$\ell_1$};
\node at (.5,.925) {$\ell_\infty$};
\foreach \x in {0,1}{\fill (\x,0) circle[radius=1.55pt] node[above=2.5pt] {$\x$};}
\begin{scope}[xshift=6.7cm]
\draw[line width=.72pt,postaction={decorate},
  decoration={markings,mark=at position .13 with {\arrow{Stealth[length=2.45mm]}},
    mark=at position .38 with {\arrow{Stealth[length=2.45mm]}},
    mark=at position .63 with {\arrow{Stealth[length=2.45mm]}},
    mark=at position .88 with {\arrow{Stealth[length=2.45mm]}}}]
(.5,0).. controls (.01,-.62) and (-.53,-.52)..(-.53,0)
.. controls (-.53,.52) and (.01,.62)..(.5,0)
.. controls (.99,-.62) and (1.53,-.52)..(1.53,0)
.. controls (1.53,.52) and (.99,.62)..(.5,0);
\foreach \x in {0,1}{\fill (\x,0) circle[radius=1.55pt] node[above=2.5pt] {$\x$};}
\node at (.5,-.72) {$\ell_8$};
\end{scope}
\end{tikzpicture}

\caption{The positively oriented loops around $0$, $1$, and $\infty$ (left),
and the figure-eight loop $\ell_{8}$ (right).\label{fig:basic-loops}}
\end{figure}
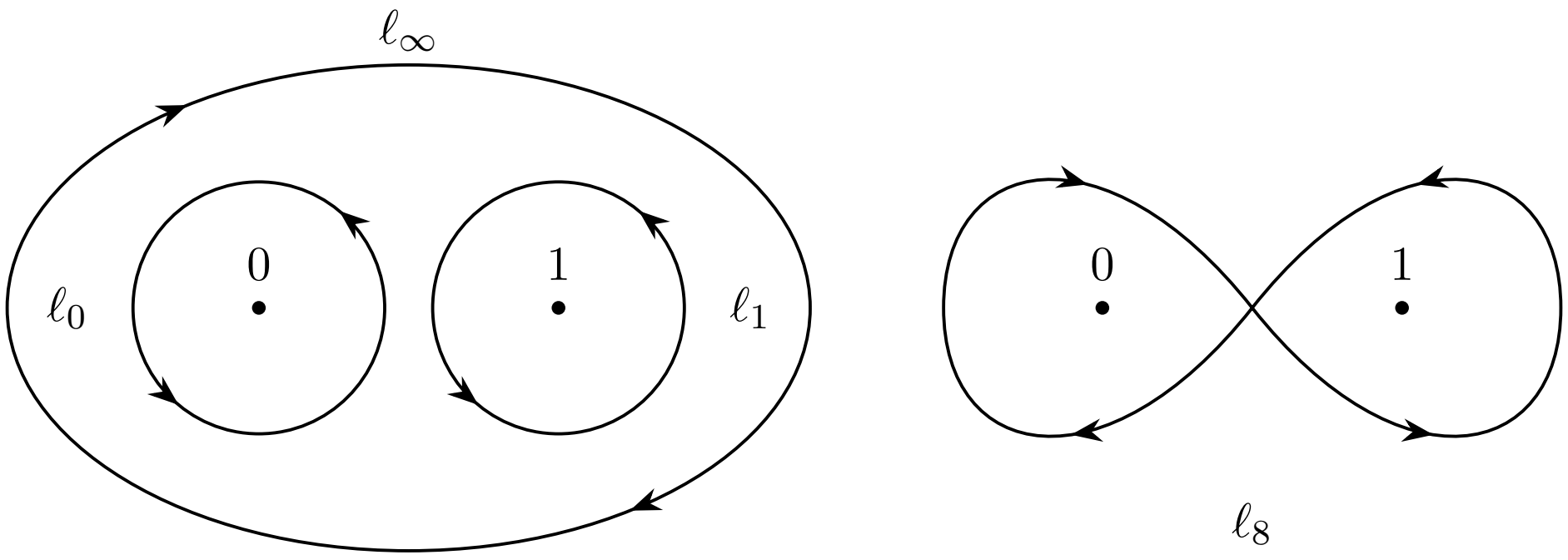

Let $\ell_{0},\ell_{1},\ell_{\infty}$ be positively oriented simple
loops around $0,1,\infty$, respectively, in $\mathbb{P}^{1}(\mathbb{C})\setminus\{0,1,\infty\}$,
as shown in \Cref{fig:basic-loops} (left).

\begin{prop}
\label{prop:basic-loops}For every word $B$ of length $m\geq1$ in
$e_{0},e_{1}$, we have 
\[
\begin{aligned}\Phi_{\ell_{0}}(B) & =\frac{(2\pi i)^{m}}{(m-1)!}\mathbf{1}_{\{B=e^{m}_{0}\}},\\
\Phi_{\ell_{1}}(B) & =\frac{(2\pi i)^{m}}{(m-1)!}\mathbf{1}_{\{B=e^{m}_{1}\}},\\
\Phi_{\ell_{\infty}}(B) & =\frac{(-2\pi i)^{m}}{(m-1)!}.
\end{aligned}
\]
\end{prop}

\begin{proof}
The formulas follow by shrinking each loop to the corresponding puncture
and taking residues.
\end{proof}

Let $\ell_{8}$ be the figure-eight loop shown in \Cref{fig:basic-loops}
(right), going once clockwise around $0$ and once counterclockwise
around $1$. We call the values 
\[
\zeta_{8}(k_{1},\ldots,k_{d})=\zeta_{\ell_{8}}(k_{1},\ldots,k_{d})
\]
 \emph{figure-eight multiple zeta values}.
\begin{example}
\label{ex:eight-six}In weight six, we have 
\[
\begin{aligned}\zeta_{8}(1,2,3) & =-\frac{(2\pi i)^{6}}{80}-3(2\pi i)^{3}\zeta(3),\\
\zeta_{8}(1,3,2) & =-\frac{(2\pi i)^{6}}{80}+3(2\pi i)^{3}\zeta(3).
\end{aligned}
\]
\end{example}

\begin{rem}
\label{rem:eight-span}Let $\mathcal{Z}_{w}$ denote the $\mathbb{Q}$-vector
space spanned by the ordinary multiple zeta values of weight $w$,
with $\mathcal{Z}_{0}=\mathbb{Q}$ and $\mathcal{Z}_{w}=0$ for $w<0$
or $w=1$. For $w\geq3$, we have 
\[
\begin{aligned} & \operatorname{span}_{\mathbb{Q}}\{\zeta_{8}(k_{1},\ldots,k_{d})\mid d\geq1,\ k_{j}\geq1,\ k_{1}+\cdots+k_{d}=w\}\\
 & \qquad\subseteq(2\pi i)^{3}\mathcal{Z}_{w-3}+(2\pi i)^{4}\mathcal{Z}_{w-4}.
\end{aligned}
\]
We conjecture that equality holds for every $w\geq3$.
\end{rem}

\subsection{Unifoil multiple zeta values\label{subsec:unifoil}}

We first apply the self-intersection formula \eqref{eq:ordinary}
to a path whose only crossing cuts out a loop around both poles.
\begin{defn}[Unifoil multiple zeta values]
\label{def:unifoil}Let $\gamma_{\mathrm{U}}$ be the path obtained
by joining $0,2,-1,1$ successively by semicircles centered on the
real axis, alternately below and above it, starting below. We call
it the \emph{unifoil path} after Turaev's unifoils \cite[Fig. 1 and Section 10]{Turaev},
ignoring the over/under information at the crossing. For $d\geq1$
and positive integers $k_{1},\ldots,k_{d}$ with $k_{d}\geq2$, define
\[
\zeta_{\mathrm{U}}(k_{1},\ldots,k_{d})=(-1)^{d}I_{\gamma_{\mathrm{U}}}(0;e_{1}e^{k_{1}-1}_{0}\cdots e_{1}e^{k_{d}-1}_{0};1).
\]
 We set $\zeta_{\mathrm{U}}(\varnothing)=1$.
\end{defn}

\begin{figure}[H]
\centering
\begin{tikzpicture}[x=1.12cm,y=1.12cm,
  arcpath/.style={black,line width=.9pt,line cap=round},
  guide/.style={black!37,line width=.55pt,dash pattern=on 2pt off 2pt},
  orient/.style={postaction={decorate},decoration={markings,
    mark=at position #1 with {\arrow{Stealth[length=2.35mm,width=1.65mm]}}}},
  pt/.style={circle,draw=black,fill=white,inner sep=0pt,minimum size=3.5pt,line width=.65pt}]
\foreach \j in {0,1,2}{
\begin{scope}[shift={(\j*4.18,0)}]
  \coordinate (P) at (.5,{-.5*sqrt(3)});
  \ifnum\j=2
    \draw[guide] (0,0) arc(180:240:1) (P) arc(300:360:1);
  \else
    \draw[arcpath,orient=.50] (0,0) arc(180:240:1);
    \draw[arcpath,orient=.64] (P) arc(300:360:1);
  \fi
  \ifnum\j=1
    \draw[guide] (P) arc(240:360:1) arc(0:180:1.5) arc(180:300:1);
  \else
    \draw[arcpath,orient=.54] (P) arc(240:360:1);
    \draw[arcpath,orient=.51] (2,0) arc(0:180:1.5);
    \draw[arcpath,orient=.52] (-1,0) arc(180:300:1);
  \fi
  \node[pt,label=above:{$0$}] at (0,0) {};
  \node[pt,label=above:{$1$}] at (1,0) {};
  \fill (P) circle[radius=1.5pt] node[below=3.5pt] {$P$};
  \ifcase\j
    \node[left=1pt] at (-1,0) {\small $-1$};
    \node[right=1pt] at (2,0) {\small $2$};
    \node at (.5,-1.72) {$\gamma_{\mathrm U}$};
  \or
    \node at (.5,-1.72) {$\eta$};
  \or
    \node at (.5,-1.72) {$\ell$};
  \fi
\end{scope}}
\end{tikzpicture}

\caption{Cutting $\gamma_{\mathrm{U}}$ at $P$ gives the shortened path $\eta$
and the loop $\ell$.\label{fig:unifoil}}
\end{figure}
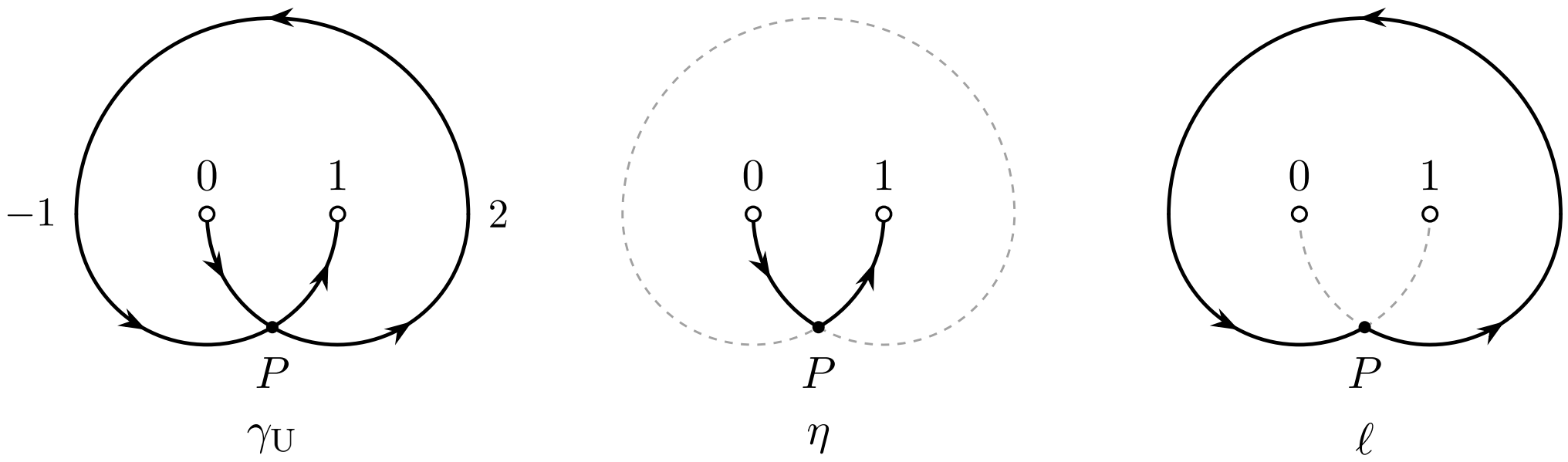

For an admissible index $\boldsymbol{k}$, let $\boldsymbol{k}^{\vee}$
be the index obtained by reversing the corresponding interior word
and interchanging $e_{0}$ and $e_{1}$. Then 
\[
\zeta_{\mathrm{U}}(\boldsymbol{k}^{\vee})=\overline{\zeta_{\mathrm{U}}(\boldsymbol{k})}.
\]
 Indeed, $t\mapsto1-\gamma_{\mathrm{U}}(1-t)$ agrees with the complex
conjugate of $\gamma_{\mathrm{U}}$ up to reparametrization. If $\boldsymbol{k}$
has weight $w$ and depth $d$, path reversal contributes $(-1)^{w}$,
while the dual index has depth $w-d$.
\begin{thm}[Sandwiched cyclic sum formula for unifoil multiple zeta values]
\label{thm:unifoil}Let $A\in\mathcal{A}^{0,1}_{\{0,1\}}$ and let
$B$ be a word of length $m\geq1$ in $e_{0},e_{1}$. Then 
\begin{equation}
\begin{aligned}I_{\gamma_{\mathrm{U}}}(S(A;B))={} & \frac{(2\pi i)^{m+1}}{(m-1)!}\,I_{\mathrm{dch}}(A)\\
 & {}+m\zeta(m+1)\,I_{\gamma_{\mathrm{U}}}(A)\left((-1)^{m}\mathbf{1}_{\{B=e^{m}_{1}\}}-\mathbf{1}_{\{B=e^{m}_{0}\}}\right).
\end{aligned}
\label{eq:unifoil-sandwich}
\end{equation}
 In particular, if $B$ contains both letters, only the first term
remains.
\end{thm}

\begin{proof}
The unique crossing $P=(1-\sqrt{3}\,i)/2$ has sign $+1$. The shortened
path $\eta$ in \Cref{fig:unifoil} can be deformed to $\mathrm{dch}$
within the closed lower half-plane, keeping its interior away from
$0$ and $1$. Thus $I_{\eta}(A)=I_{\mathrm{dch}}(A)$. The loop $\ell$
goes once counterclockwise around both poles and is freely homotopic
to $\ell^{-1}_{\infty}$. Reversing the orientation in \Cref{prop:basic-loops}
gives 
\[
\Phi_{\ell}(B)=\frac{(2\pi i)^{m}}{(m-1)!}.
\]
 Substitution in \eqref{eq:ordinary} proves \eqref{eq:unifoil-sandwich}.
\end{proof}

\begin{cor}[Cyclic sum formula]
\label{cor:unifoil-cyclic}Let $k_{1},\ldots,k_{d}$ be positive
integers, at least one of which is greater than $1$, and put $m=k_{1}+\cdots+k_{d}$.
Reading subscripts modulo $d$, we have 
\begin{equation}
\begin{aligned} & \sum^{d}_{j=1}\zeta_{\mathrm{U}}(k_{j+1},\ldots,k_{j+d-1},k_{j}+1)\\
 & \quad-\sum^{d}_{j=1}\sum^{k_{j}-1}_{h=1}\zeta_{\mathrm{U}}(h,k_{j+1},\ldots,k_{j+d-1},k_{j}+1-h)=\frac{(-1)^{d}(2\pi i)^{m+1}}{(m-1)!}.
\end{aligned}
\label{eq:unifoil-cyclic}
\end{equation}
\end{cor}

\begin{proof}
Take $A=e_{0}e_{1}$ and $B=e_{1}e^{k_{1}-1}_{0}\cdots e_{1}e^{k_{d}-1}_{0}$
in \eqref{eq:unifoil-sandwich}. The assertion follows by the same
calculation as in \Cref{subsec:classical}.
\end{proof}

Taking $A=e_{0}e_{1}$ and $B=e^{m}_{0}$ in \eqref{eq:unifoil-sandwich}
gives the values of depth one. Indeed, since $S(e_{0}e_{1};e^{m}_{0})=me_{0}e_{1}e^{m}_{0}e_{1}$,
we obtain 
\[
-m\zeta_{\mathrm{U}}(m+1)=\frac{(2\pi i)^{m+1}}{(m-1)!}-m\zeta(m+1).
\]
 Thus 
\begin{equation}
\zeta_{\mathrm{U}}(n)=\zeta(n)-\frac{(2\pi i)^{n}}{(n-1)!}\qquad(n\geq2).\label{eq:unifoil-depth-one}
\end{equation}

\begin{cor}[Derivation relations]
\label{cor:unifoil-derivations}For every admissible interior word
$u$ in $e_{0},e_{1}$ and every $n\geq1$, we have 
\[
I_{\gamma_{\mathrm{U}}}(0;\partial_{n}u;1)=\begin{cases}
2\pi i\bigl(I_{\mathrm{dch}}(0;u;1)-I_{\gamma_{\mathrm{U}}}(0;u;1)\bigr) & (n=1),\\
0 & (n\geq2).
\end{cases}
\]
\end{cor}

\begin{proof}
For $n=1$, apply \Cref{thm:hoffman-paths} to the unique positive
crossing of $\gamma_{\mathrm{U}}$. The shortened path gives $I_{\mathrm{dch}}(0;u;1)$.
For $n\geq2$, set $m=n-1$ and apply \eqref{eq:unifoil-sandwich}
by linearity to $B=(e_{0}-e_{1})^{m}$. The crossing term vanishes
because the coefficients of the words in $B$ sum to zero. The two
endpoint contributions cancel since the coefficients of $e^{m}_{0}$
and $e^{m}_{1}$ are $1$ and $(-1)^{m}$, respectively. The result
follows from 
\[
S(e_{0}ue_{1};(e_{0}-e_{1})^{m})=m\,e_{0}(\partial_{m+1}u)e_{1}.
\]
\end{proof}

\subsection{Bifoil multiple zeta values\label{subsec:bifoil}}

We next consider a path with two crossings. Each crossing cuts out
a loop around just one pole, so both crossing terms in \eqref{eq:ordinary}
vanish whenever $B$ contains both letters.
\begin{defn}[Bifoil multiple zeta values]
\label{def:bifoil}Let $\gamma_{\mathrm{B}}$ be the path obtained
by joining $0,2,\tfrac{1}{2},-1,1$ successively by semicircles centered
on the real axis, alternately below and above it, starting below.
We call it the \emph{bifoil path} after Turaev's bifoils \cite[Fig. 2 and Section 10]{Turaev},
ignoring the over/under information at the crossings. For $d\geq1$
and positive integers $k_{1},\ldots,k_{d}$ with $k_{d}\geq2$, define
\[
\zeta_{\mathrm{B}}(k_{1},\ldots,k_{d})=(-1)^{d}I_{\gamma_{\mathrm{B}}}(0;e_{1}e^{k_{1}-1}_{0}\cdots e_{1}e^{k_{d}-1}_{0};1).
\]
 We set $\zeta_{\mathrm{B}}(\varnothing)=1$.
\end{defn}

\begin{figure}[H]
\centering
\begin{tikzpicture}[x=1.15cm,y=1.15cm,
  arcpath/.style={black,line width=.92pt,line cap=round},
  guide/.style={black!40,line width=.55pt,dash pattern=on 2pt off 2pt},
  orient/.style={postaction={decorate},decoration={markings,
    mark=at position #1 with {\arrow{Stealth[length=2.3mm,width=1.55mm]}}}},
  pt/.style={circle,draw=black,fill=white,inner sep=0pt,
    minimum size=3.5pt,line width=.65pt}]
\foreach \j in {0,1,2}{
\begin{scope}[shift={(\j*4.2,0)}]
  \coordinate (P) at (.2,-.6);
  \coordinate (Q) at (.8,.6);
  \ifnum\j=0
    \draw[arcpath] (0,0) arc(180:216.869898:1);
    \draw[arcpath] (Q) arc(36.869898:0:1);
  \else
    \draw[guide] (0,0) arc(180:216.869898:1)
                 (Q) arc(36.869898:0:1);
  \fi
  \ifnum\j=2
    \draw[guide] (P) arc(216.869898:360:1) arc(0:126.869898:.75);
  \else
    \draw[arcpath,orient=.54] (P) arc(216.869898:360:1);
    \draw[arcpath,orient=.53] (2,0) arc(0:126.869898:.75);
  \fi
  \ifnum\j=1
    \draw[guide] (P) arc(-53.130102:-180:.75) arc(180:36.869898:1);
  \else
    \draw[arcpath,orient=.53] (P) arc(-53.130102:-180:.75);
    \draw[arcpath,orient=.54] (-1,0) arc(180:36.869898:1);
  \fi
  \draw[arcpath,orient=.5] (Q) arc(126.869898:180:.75)
                                 arc(0:-53.130102:.75);
  \node[pt,label=above:{$0$}] at (0,0) {};
  \node[pt,label=below:{$1$}] at (1,0) {};
  \fill (P) circle[radius=1.4pt] node[below=3pt] {$P$};
  \fill (Q) circle[radius=1.4pt] node[above=3pt] {$Q$};
  \ifcase\j
    \node[left=1pt] at (-1,0) {\small $-1$};
    \node[right=1pt] at (2,0) {\small $2$};
    \node at (.5,-1.56) {$\gamma_{\mathrm B}$};
  \or
    \node at (.5,-1.56) {$\ell_P$};
  \or
    \node at (.5,-1.56) {$\ell_Q$};
  \fi
\end{scope}}
\end{tikzpicture}

\caption{The bifoil path and the loops cut out at $P$ and $Q$, shown in solid
lines.\label{fig:bifoil}}
\end{figure}
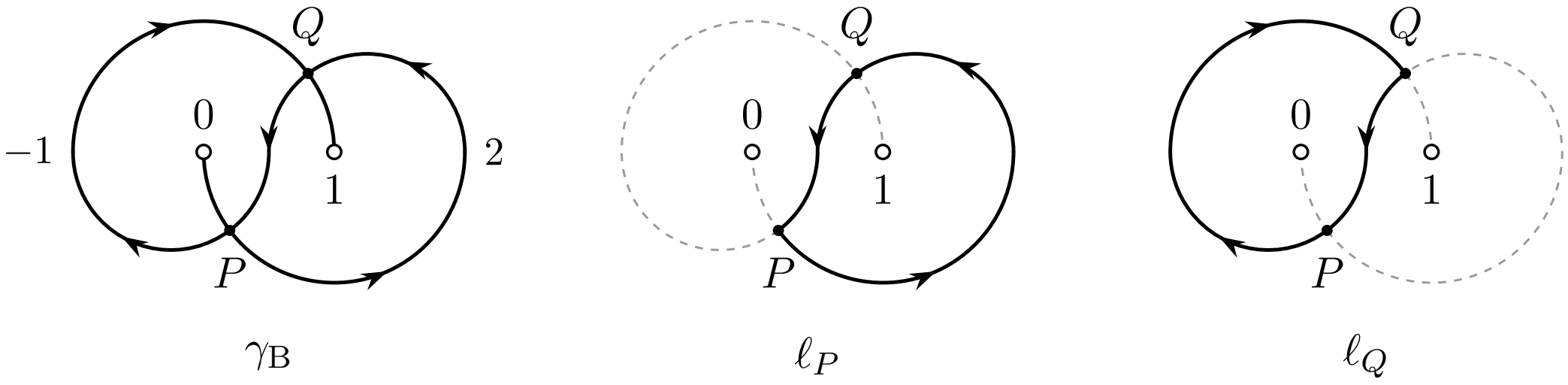

The path $t\mapsto1-\gamma_{\mathrm{B}}(1-t)$ agrees with $\gamma_{\mathrm{B}}$
up to reparametrization. Hence the same argument as in \Cref{subsec:unifoil}
gives duality without complex conjugation. For every admissible index
$\boldsymbol{k}$, we have 
\[
\zeta_{\mathrm{B}}(\boldsymbol{k}^{\vee})=\zeta_{\mathrm{B}}(\boldsymbol{k}).
\]

\begin{thm}[Sandwiched cyclic sum formula for bifoil multiple zeta values]
\label{thm:bifoil}Let $A\in\mathcal{A}^{0,1}_{\{0,1\}}$ and let
$B$ be a word of length $m\geq1$ in $e_{0},e_{1}$. Then 
\begin{equation}
\begin{aligned}I_{\gamma_{\mathrm{B}}}(S(A;B))={} & m\left((-1)^{m}\mathbf{1}_{\{B=e^{m}_{1}\}}-\mathbf{1}_{\{B=e^{m}_{0}\}}\right)\\
 & {}\times\left(\zeta(m+1)I_{\gamma_{\mathrm{B}}}(A)+\frac{(-2\pi i)^{m+1}}{m!}I_{\mathrm{dch}}(A)\right).
\end{aligned}
\label{eq:bifoil-sandwich}
\end{equation}
 In particular, $I_{\gamma_{\mathrm{B}}}(S(A;B))=0$ whenever $B$
contains both letters.
\end{thm}

\begin{proof}
The path visits $P=(1-3i)/5$ and $Q=(4+3i)/5$ in the order $P,Q,P,Q$.
The crossing signs at $P$ and $Q$ are $-1$ and $+1$, respectively.
As shown in \Cref{fig:bifoil}, the loops $\ell_{P}$ and $\ell_{Q}$
are freely homotopic to $\ell_{1}$ and $\ell^{-1}_{0}$, respectively.
By \Cref{prop:basic-loops}, 
\[
\Phi_{\ell_{P}}(B)=\frac{(2\pi i)^{m}}{(m-1)!}\mathbf{1}_{\{B=e^{m}_{1}\}},\qquad\Phi_{\ell_{Q}}(B)=\frac{(-2\pi i)^{m}}{(m-1)!}\mathbf{1}_{\{B=e^{m}_{0}\}}.
\]
 Let $\eta_{P}$ and $\eta_{Q}$ be the corresponding shortened paths.
Removing $\ell_{P}$ leaves a clockwise turn around $0$ at the start
of $\mathrm{dch}$, while removing $\ell_{Q}$ leaves a counterclockwise
turn around $1$ at the end. These turns can be shrunk to the respective
endpoints without affecting the integral, since $A$ is admissible.
Thus 
\[
I_{\eta_{P}}(A)=I_{\eta_{Q}}(A)=I_{\mathrm{dch}}(A).
\]
 Substitution in \eqref{eq:ordinary} proves \eqref{eq:bifoil-sandwich}.
\end{proof}

\begin{cor}[Cyclic sum formula]
\label{cor:bifoil-cyclic}Let $k_{1},\ldots,k_{d}$ be positive integers,
at least one of which is greater than $1$. Reading subscripts modulo
$d$, we have 
\begin{equation}
\begin{aligned} & \sum^{d}_{j=1}\zeta_{\mathrm{B}}(k_{j+1},\ldots,k_{j+d-1},k_{j}+1)\\
 & \qquad=\sum^{d}_{j=1}\sum^{k_{j}-1}_{h=1}\zeta_{\mathrm{B}}(h,k_{j+1},\ldots,k_{j+d-1},k_{j}+1-h).
\end{aligned}
\label{eq:bifoil-cyclic}
\end{equation}
 
\end{cor}

\begin{proof}
Take $A=e_{0}e_{1}$ and $B=e_{1}e^{k_{1}-1}_{0}\cdots e_{1}e^{k_{d}-1}_{0}$
in \eqref{eq:bifoil-sandwich}. The assertion follows by the same
calculation as in \Cref{subsec:classical}.
\end{proof}

Taking $A=e_{0}e_{1}$ and $B=e^{n-1}_{0}$ in \eqref{eq:bifoil-sandwich},
we obtain
\begin{equation}
\zeta_{\mathrm{B}}(n)=\zeta(n)+\frac{(-2\pi i)^{n}}{(n-1)!}\qquad(n\geq2).\label{eq:bifoil-depth-one}
\end{equation}

\begin{cor}[Derivation relations]
\label{cor:bifoil-derivations}For every admissible interior word
$u$ in $e_{0},e_{1}$ and every $n\geq1$, we have 
\[
I_{\gamma_{\mathrm{B}}}(0;\partial_{n}u;1)=0.
\]
\end{cor}

\begin{proof}
For $n=1$, apply \Cref{thm:hoffman-paths} with $A=e_{0}ue_{1}$.
Both shortened paths give $I_{\mathrm{dch}}(A)$, so the two crossings
contribute the same difference $I_{\mathrm{dch}}(A)-I_{\gamma_{\mathrm{B}}}(A)$
with opposite signs. For $n\geq2$, take $B=(e_{0}-e_{1})^{n-1}$
in \eqref{eq:bifoil-sandwich} by linearity. The two pure words contribute
opposite terms, and the assertion follows from 
\[
S(e_{0}ue_{1};(e_{0}-e_{1})^{n-1})=(n-1)e_{0}(\partial_{n}u)e_{1}.
\]
\end{proof}

\section{Dimension of the space of sandwiched cyclic sum relations\label{sec:dimension}}

We determine the dimension of the space $\mathsf{S}_{k}$ introduced
in \Cref{sec:intro}. Throughout this section we work with the algebra
of admissible interior words
\[
M=\bigoplus_{k\ge0}M_{k}=\mathbb{Q}\,1\oplus e_{1}\mathcal{A}_{\{0,1\}}e_{0},
\]
graded by length. A word in $e_{0},e_{1}$ is \emph{mixed} if it contains
both letters. For each mixed word $B$, define $S^{\circ}_{B}\colon M\to M$
by
\[
e_{0}S^{\circ}_{B}(u)e_{1}=S(e_{0}ue_{1};B)\qquad(u\in M).
\]
By \Cref{thm:mzv}, $S^{\circ}_{B}$ is well defined. It depends only
on the cyclic class $\operatorname{cyc}(B)$, which we also denote
by $B$.

For $k\ge2$, put
\[
\mathsf{S}^{\circ}_{k}=\sum_{\substack{B\ \mathrm{mixed\ cyclic},\ n\ge0\\
n+|B|+1=k
}
}S^{\circ}_{B}(M_{n})\subseteq M_{k}.
\]
Then
\[
\mathsf{S}_{k}=e_{0}\mathsf{S}^{\circ}_{k}e_{1},\qquad\dim_{\mathbb{Q}}\mathsf{S}_{k}=\dim_{\mathbb{Q}}\mathsf{S}^{\circ}_{k}.
\]
We have $\mathsf{S}^{\circ}_{2}=0$, and the $S^{\circ}_{B}(1)$ give
the classical cyclic sum relations. We compute the rank of the formal
relations, without adjoining the extra derivation relations in $\widetilde{\mathsf{S}}_{k}$.
\begin{thm}[Dimension formula]
\label{thm:dimension}Let $N_{m}$ be the number of cyclic words
of length $m$ in $e_{0},e_{1}$, so that 
\[
N_{m}=\frac{1}{m}\sum_{d\mid m}\varphi(d)\,2^{m/d},
\]
where $\varphi$ is Euler's totient function. In $\mathbb{Q}[[t]]$
we have 
\begin{equation}
1+\sum_{k\ge2}\bigl(2^{k-2}-\dim_{\mathbb{Q}}\mathsf{S}^{\circ}_{k}\bigr)t^{k}=\frac{(1-t)^{2}}{1-2t}\prod_{m\ge2}(1-t^{m+1})^{N_{m}-2}.\label{eq:dimension-series}
\end{equation}
In particular, for $k\ge2$, 
\begin{equation}
\dim_{\mathbb{Q}}\mathsf{S}^{\circ}_{k}=2^{k-2}-[t^{k}]\left(\frac{(1-t)^{2}}{1-2t}\prod^{k-1}_{m=2}(1-t^{m+1})^{N_{m}-2}\right).\label{eq:dimension-coefficient}
\end{equation}
\end{thm}

\begin{rem}
\label{rem:dimension-asymptotic}The generating function \eqref{eq:dimension-series}
yields the asymptotic formula
\[
2^{k-2}-\dim_{\mathbb{Q}}\mathsf{S}^{\circ}_{k}\sim C\frac{2^{k-2}}{\sqrt{k}}\qquad(k\to\infty),
\]
where
\[
C=\frac{1}{\sqrt{\pi}}\exp\left(\sum_{m\geq1}\left((N_{m}-2)\log(1-2^{-m-1})+\frac{1}{2m}\right)\right)=1.06918272\ldots
\]
\end{rem}

\subsection{Overview of the proof}

We deduce \Cref{thm:dimension} from \Cref{thm:freeness} by comparing
Hilbert series. The exponent $N_{m}-2$ in \eqref{eq:dimension-series}
counts the mixed cyclic words of length $m$.

By \Cref{lem:insertion-commutator},
\[
\mathfrak{g}=\operatorname{span}_{\mathbb{Q}}\{S^{\circ}_{B}\mid B\text{ is a mixed cyclic word}\}
\]
is a graded Lie algebra with $S^{\circ}_{B}$ of weight $|B|+1$.
\begin{thm}[Freeness]
\label{thm:freeness}The operators $S^{\circ}_{B}$, indexed by mixed
cyclic words $B$, form a basis of $\mathfrak{g}$, and $M$ is a
free graded left $U(\mathfrak{g})$-module.
\end{thm}

To prove \Cref{thm:freeness}, we factor each word $w\in M$ into
words $W_{h}$ on alphabets $\mathcal{B}_{h}$ indexed by $h\geq2$.
The part of $S^{\circ}_{B}(w)$ of highest multidegree is obtained
by shuffling one $W_{h}$ with a sum of letters (\Cref{lem:leading-insertion}).
For a suitable representative of $B$, the leading word is obtained
by adding $Be_{0}$ to the Chen--Fox--Lyndon factorization of $W_{h}$.
The words with no such factors form a free basis.

\subsection{Insertion operators and their commutators}

Fix a mixed cyclic word $B$ of length $m$ and put
\[
R_{B}=\sum_{\rho\in\mathbb{Z}/m\mathbb{Z}}B^{\rho},\qquad\widetilde{R}_{B}=\sum_{\rho\in\mathbb{Z}/m\mathbb{Z}}\widetilde{B^{\rho}}.
\]
Grouping each gap in \eqref{eq:S} with the letter preceding it gives,
for every word $u\in M$,
\begin{equation}
S^{\circ}_{B}(u)=(R_{B}e_{0}-\widetilde{R}_{B})u+\sum_{u=xe_{a}y}xe_{a}(R_{B}e_{a}-\widetilde{R}_{B})y+ue_{1}R_{B}.\label{eq:interior-insertion}
\end{equation}

Recall that a linear endomorphism $f$ of a unital algebra is a \emph{generalized
derivation} if $f(xy)=f(x)y+xf(y)-xf(1)y$ for all $x,y$ (cf. Nakajima
\cite[(1.3)]{Nakajima}). On $\mathcal{A}_{\{0,1\}}$, the sum in
\eqref{eq:interior-insertion} defines a derivation and the other
two terms are left and right multiplications. Thus $S^{\circ}_{B}$
is a generalized derivation of $M$ with
\[
S^{\circ}_{B}(1)=R_{B}e_{0}+e_{1}R_{B}-\widetilde{R}_{B}.
\]

The elements $R_{B},\widetilde{R}_{B}$ are independent of the representative
of $B$. We extend $\operatorname{cyc}$ and $B\mapsto(R_{B},\widetilde{R}_{B},S^{\circ}_{B})$
by linearity.
\begin{lem}
\label{lem:insertion-commutator}For mixed cyclic words $B,C$, we
have
\[
[S^{\circ}_{B},S^{\circ}_{C}]=S^{\circ}_{F(B,C)},\qquad F(B,C)=\operatorname{cyc}(\widetilde{R}_{C}R_{B}-\widetilde{R}_{B}R_{C}).
\]
Every cyclic word occurring in $F(B,C)$ is mixed and has length $|B|+|C|+1$.
\end{lem}

\begin{proof}
For this proof, define $S_{B}$ on $\mathcal{A}_{\{0,1\}}$ by
\[
S_{B}(1)=\widetilde{R}_{B},\qquad S_{B}(e_{a})=e_{a}R_{B}e_{a},\qquad S_{B}(A)=S(A;B)\quad(|A|\ge2),
\]
and extend linearly in $B$. This is a generalized derivation since
the gap between nonempty words $U,V$ contributes $-U\widetilde{R}_{B}V$
in \eqref{eq:S}. By \Cref{thm:mzv} and symmetry under $e_{0}\leftrightarrow e_{1}$,
it preserves $\mathcal{A}^{i,j}_{\{0,1\}}$ for $(i,j)=(0,1),(1,0)$.

Put $K=[S_{B},S_{C}]$. By \cite[p. 349]{Nakajima}, $K$ is again
a generalized derivation. The product rule gives $K(e_{a})=e_{a}Pe_{a}$
and $K(1)=Q$, where
\[
\begin{aligned}P & =S_{B}(R_{C})-S_{C}(R_{B})+R_{B}\widetilde{R}_{C}+\widetilde{R}_{C}R_{B}-R_{C}\widetilde{R}_{B}-\widetilde{R}_{B}R_{C},\\
Q & =S_{B}(\widetilde{R}_{C})-S_{C}(\widetilde{R}_{B}).
\end{aligned}
\]
For $i\ne j$, $K(e_{i}e_{j})=e_{i}(Pe_{i}+e_{j}P-Q)e_{j}$ is admissible.
Comparing coefficients at both ends gives
\[
[e_{a}Ue_{b}]Q=\delta_{ab}[e_{a}U]P=\delta_{ab}[Ue_{b}]P.
\]
Thus $P$ is cyclically invariant and $(P,Q)=(R_{G},\widetilde{R}_{G})$
with $G=\operatorname{cyc}(P)/(|B|+|C|+1)$.

In $\operatorname{cyc}(P)$, letter insertions in $R_{C}$ contribute
$|C|$ copies of $\operatorname{cyc}(\widetilde{R}_{C}R_{B})$, and
gap insertions in $R_{B}$ contribute $|B|+1$ more, counting both
end gaps. Antisymmetrizing in $B,C$ gives $G=F(B,C)$. Since $K$
and $S_{G}$ agree on $1,e_{0},e_{1}$, the product rule gives $K=S_{G}$.
Applying this identity to $e_{0}ue_{1}$ and removing the endpoints
gives the assertion.
\end{proof}

\subsection{The leading part of an insertion}

For the rest of this section, put
\[
z_{k}=e_{1}e^{k-1}_{0}\quad(k\geq1),\qquad\mathcal{B}_{h}=\{z_{1},\ldots,z_{h-1}\}^{*}z_{h}\quad(h\geq2).
\]
We regard each element of $\mathcal{B}_{h}$ as a single letter and
write $\shuffle_{h}$ for the shuffle product on this alphabet. Each
word $w=z_{k_{1}}\cdots z_{k_{r}}$ in $M$ factors uniquely as
\[
w=\cdots W_{4}W_{3}W_{2},\qquad W_{h}\in\mathcal{B}^{*}_{h},
\]
with all but finitely many $W_{h}$ empty. For example,
\[
w=\underbrace{(z_{2}z_{4})(z_{1}z_{2}z_{4})}_{W_{4}}\underbrace{(z_{3})}_{W_{3}}\underbrace{(z_{1}z_{2})}_{W_{2}}.
\]

Define the multidegree of $w$ by
\[
\deg w=(\ldots,\deg_{4}W_{4},\deg_{3}W_{3},\deg_{2}W_{2}),
\]
where $\deg_{h}W_{h}$ counts the letters of $W_{h}$ in the alphabet
$\mathcal{B}_{h}$. Compare multidegrees lexicographically, starting
with the largest index at which they differ.

Fix a mixed cyclic word $B$ and write it as a cyclic word in the
$z_{k}$. Let $h-1$ be its largest index. Sums over $B=Vz_{c}$ count
cyclic choices of the last letter with multiplicity.
\begin{lem}
\label{lem:leading-insertion}The part of $S^{\circ}_{B}(w)$ of highest
multidegree is
\[
\cdots W_{h+1}\left(\left(\sum_{B=Vz_{h-1}}Vz_{h}\right)\shuffle_{h}W_{h}\right)W_{h-1}\cdots W_{2}.
\]
Its multidegree is obtained from $\deg w$ by increasing the $h$-th
component by one.
\end{lem}

\begin{proof}
Writing \eqref{eq:interior-insertion} in the letters $z_{k}$, we
obtain
\begin{align*}
S^{\circ}_{B}(w)=\sum_{B=Vz_{c}}\Biggl[ & Vz_{c+1}w+\sum_{w=w'z_{a}w''}\left(\sum^{a}_{i=2}-\sum^{c}_{i=2}\right)w'z_{i}Vz_{a+c+1-i}w''\\
 & +\sum_{w=w'w''}\sum^{c-1}_{i=1}w'z_{i}Vz_{c+1-i}w''-\sum_{w=w'z_{a}w''}\sum^{a-1}_{i=1}w'z_{i}Vz_{c}z_{a+1-i}w''\Biggr],
\end{align*}
where $w'$ and $w''$ are possibly empty words in the $z_{k}$.

The terms of highest multidegree come from the first term and from
$i=a$ in the second, both with $c=h-1$. They are precisely
\[
\begin{array}{ll}
Vz_{h}w, & w\in\{z_{1},\ldots,z_{h}\}^{*},\\
w'z_{a}Vz_{h}w'', & w=w'z_{a}w'',\quad a\geq h,\quad w''\in\{z_{1},\ldots,z_{h}\}^{*}.
\end{array}
\]
The first possible insertion is just after the last index $>h$, or
at the start of $w$ if there is none. Thus $Vz_{h}$ is inserted
at the start of $W_{h}$ and after each of its letters, giving the
stated shuffle product.
\end{proof}

\subsection{Lyndon factorization and freeness}

Fix a total order on each alphabet $\mathcal{B}_{h}$ and equip $\mathcal{B}^{*}_{h}$
with the induced lexicographic order. Order the words in $M$ first
by multidegree and then lexicographically by the tuples $(\ldots,W_{4},W_{3},W_{2})$,
starting with the largest index at which they differ. Call the largest
word with nonzero coefficient the \emph{leading word}.

Recall that a \emph{Lyndon word} is a nonempty word strictly smaller
than each of its nonempty proper suffixes. By the Chen--Fox--Lyndon
theorem, each $W_{h}$ has a unique factorization
\[
W_{h}=L_{1}\cdots L_{s},\qquad L_{1}\geq\cdots\geq L_{s},
\]
where the $L_{j}$ are Lyndon words on $\mathcal{B}_{h}$.

For a letter $x\in\mathcal{B}_{h}$, the largest word in $x\shuffle_{h}W_{h}$
is
\[
L_{1}\cdots L_{i}\,x\,L_{i+1}\cdots L_{s},\qquad i=\#\{j\mid L_{j}\geq x\}.
\]

For each mixed cyclic word $B$ with largest index $h-1$, choose
a representative $B=Vz_{h-1}$ for which $Be_{0}=Vz_{h}$ is maximal
in $\mathcal{B}_{h}$ among all such cyclic choices. Let $\mathcal{V}$
be the set of words in $M$ for which no $W_{h}$ has a Lyndon factor
of the form $Be_{0}$ for any of the chosen representatives $B$.
\begin{example}
\label{ex:lyndon-seven}Suppose that $z_{1}z_{3}<z_{3}$ in $\mathcal{B}_{3}$.
The word $(z_{1}z_{3})(z_{3})$ is a Lyndon word of length two on
this alphabet, so it belongs to $\mathcal{V}$. In reverse order,
$(z_{3})(z_{1}z_{3})$ is the leading word of $S^{\circ}_{z_{2}}S^{\circ}_{z_{1}z_{2}}(1)$.
\end{example}

\begin{proof}[Proof of \Cref{thm:freeness}]
By \Cref{lem:leading-insertion} and the shuffle rule above, the
leading word of $S^{\circ}_{B}(w)$ is obtained by adding $Be_{0}$
to the Lyndon factors of $W_{h}$, leaving the other $W_{j}$ unchanged.
This operation strictly preserves the order on $M$. Indeed, all multidegrees
undergo the same shift. For two words of equal multidegree, the two
factors $W_{h}$ have the same length over $\mathcal{B}_{h}$, so
inserting $Be_{0}$ at the same position in both preserves the order
of the tuples. In particular, this holds for a position giving the
leading word for the smaller input. Thus the rule applies successively
to iterated insertions.

Since deleting the final $e_{0}$ from the leading word $Be_{0}$
of $S^{\circ}_{B}(1)$ recovers $B$, the $S^{\circ}_{B}$ form a
basis of $\mathfrak{g}$. Fix any total order on the mixed cyclic
words. The leading words of
\[
S^{\circ}_{B_{1}}\cdots S^{\circ}_{B_{r}}(v),\qquad B_{1}\geq\cdots\geq B_{r},\quad v\in\mathcal{V},\quad r\geq0,
\]
run through the words in $M$ exactly once. Indeed, deleting all Lyndon
factors of the form $Be_{0}$ recovers $v$, and the deleted factors
determine the ordered list $B_{1},\ldots,B_{r}$. By triangularity
in each weight, the displayed family is a basis of $M$. The Poincaré--Birkhoff--Witt
theorem now gives $\mathcal{V}$ as a free $U(\mathfrak{g})$-basis
of $M$.
\end{proof}

\begin{proof}[Proof of \Cref{thm:dimension}]
Burnside's lemma gives the stated formula for $N_{m}$. By \Cref{thm:freeness},
$\dim\mathfrak{g}_{m+1}=N_{m}-2$ for $m\ge2$. Freeness and the PBW
theorem give
\[
H_{M/\mathfrak{g}M}(t)=\frac{H_{M}(t)}{H_{U(\mathfrak{g})}(t)}=\frac{(1-t)^{2}}{1-2t}\prod_{m\ge2}(1-t^{m+1})^{N_{m}-2}.
\]
Since $\mathfrak{g}M=\bigoplus_{k\ge2}\mathsf{S}^{\circ}_{k}$, this
is \eqref{eq:dimension-series}. Taking coefficients gives \eqref{eq:dimension-coefficient}.
\end{proof}

\section{Full-variable relations\label{sec:full-variable}}

In this section, we show that all full-variable relations are generated
by the generalized Hoffman relations and their shuffle products. Fix
$n\ge1$. Let $Z=\{z_{1},\ldots,z_{n}\}$ be a set of independent
variables and set $\Sigma=\{0,1\}\cup Z$. Let
\[
\mathcal{F}_{n}=\operatorname{span}_{\mathbb{Q}}\left\{ e_{a_{1}}\cdots e_{a_{n+1}}\ \middle|\ \begin{array}{l}
a_{i}\in\Sigma,\quad a_{1}\ne0,\quad a_{n+1}\ne1,\\
Z\subseteq\{a_{1},\ldots,a_{n+1}\}
\end{array}\right\} .
\]
For example, 
\[
\begin{aligned}\mathcal{F}_{1} & =\operatorname{span}_{\mathbb{Q}}\{e_{1}e_{z_{1}},\,e_{z_{1}}e_{0},\,e^{2}_{z_{1}}\},\\[6pt]
\mathcal{F}_{2} & =\bigoplus_{\substack{(a,b)=(z_{1},z_{2}),\\
(z_{2},z_{1})
}
}\operatorname{span}_{\mathbb{Q}}\left\{ \begin{array}{l}
e_{1}e_{a}e_{b},\quad e_{a}e_{1}e_{b},\\
e_{a}e_{b}e_{0},\quad e_{a}e_{0}e_{b},\\
e^{2}_{a}e_{b},\quad e_{a}e_{b}e_{a},\quad e_{a}e^{2}_{b}
\end{array}\right\} .
\end{aligned}
\]
We regard the integrals along $\mathrm{dch}$ as functions of the
$z_{i}$ on $(\mathbb{C}\setminus[0,1])^{n}$ and define the space
of full-variable relations 
\[
\mathsf{R}_{n}=\{R\in\mathcal{F}_{n}\mid I_{\mathrm{dch}}(0;R;1)\equiv0\}.
\]
Both the sandwiched cyclic sum formula and the generalized Hoffman
relation yield elements of $\mathsf{R}_{n}$. 

Write $H=H_{0,1}$ for the derivation of $\mathcal{A}_{\Sigma}$ given
by
\begin{equation}
H(e_{a})=e^{2}_{a}-e_{a}e_{0}-e_{1}e_{a}\qquad(a\in\Sigma).\label{eq:hoffman-derivation}
\end{equation}
We denote the shuffle product by $\shuffle$. For $a\in\{0,1\}$,
put
\[
\mathcal{F}^{\widehat{a}}_{n}=\mathcal{F}_{n}\cap\mathcal{A}_{\Sigma\setminus\{a\}}.
\]

\begin{thm}[Bases of full-variable integrals and their relations]
\label{thm:full-basis}(i) For each $a\in\{0,1\}$, the family
\[
\left\{ I_{\mathrm{dch}}(0;W;1)\ \middle|\ W\text{ is a word in }\mathcal{F}^{\widehat{a}}_{n}\right\} 
\]
is a $\mathbb{Q}$-basis of $I_{\mathrm{dch}}(0;\mathcal{F}_{n};1)$.

(ii) The family
\[
\left\{ H(e_{z_{\sigma(1)}}\cdots e_{z_{\sigma(k)}})\shuffle e_{z_{\sigma(k+1)}}\cdots e_{z_{\sigma(n)}}\ \middle|\ \begin{array}{l}
1\le k\le n,\\
\sigma\in\mathfrak{S}_{n}
\end{array}\right\} 
\]
is a $\mathbb{Q}$-basis of $\mathsf{R}_{n}$. The second factor is
the empty word for $k=n$.

In particular,
\[
\dim_{\mathbb{Q}}I_{\mathrm{dch}}(0;\mathcal{F}_{n};1)=\frac{n(n+3)n!}{2},\qquad\dim_{\mathbb{Q}}\mathsf{R}_{n}=n\cdot n!.
\]
\end{thm}

\begin{proof}
Let $\mathsf{H}_{n}$ be the span of the $n\cdot n!$ elements in
(ii). By \Cref{thm:hoffman-paths} and the shuffle product formula,
$\mathsf{H}_{n}\subseteq\mathsf{R}_{n}$. Let $UV$ be a permutation
of the letters indexed by $Z$, with $V\ne1$ and $U$ possibly empty.
By \eqref{eq:hoffman-derivation}, the terms of $H(W)$ containing
$e_{1}$ sum to $We_{1}-e_{1}\shuffle W$ for any word $W$ in the
letters indexed by $Z$. Thus,
\[
\begin{aligned}H(U)\shuffle V-H(U\shuffle V) & \equiv(Ue_{1})\shuffle V-(U\shuffle V)e_{1}\\
 & =Ue_{1}V+\sum_{\substack{V=XY\\
X,Y\ne1
}
}(U\shuffle X)e_{1}Y
\end{aligned}
\]
modulo $\mathcal{F}^{\widehat{1}}_{n}$. Since the left-hand side
belongs to $\mathsf{H}_{n}$ and $|Y|<|V|$ in the sum, induction
on $|V|$ gives $Ue_{1}V\in\mathsf{H}_{n}+\mathcal{F}^{\widehat{1}}_{n}$.
Hence $\mathcal{F}_{n}=\mathsf{H}_{n}+\mathcal{F}^{\widehat{1}}_{n}$.

For $0<t<1$, set $z_{j}=j/t$ and scale the path by $t$. The integrals
associated with the words in $\mathcal{F}^{\widehat{1}}_{n}$ become
hyperlogarithms in $t$ indexed by distinct words over $\{0,1,\ldots,n\}$.
Their linear independence \cite[Lemma 3.3.5]{Panzer} gives $\mathsf{R}_{n}\cap\mathcal{F}^{\widehat{1}}_{n}=0$.
Thus $\mathsf{R}_{n}=\mathsf{H}_{n}$ and $\mathcal{F}_{n}=\mathsf{R}_{n}\oplus\mathcal{F}^{\widehat{1}}_{n}$.
This proves the spanning assertion in (ii) as well as (i) for $a=1$.
The case $a=0$ is entirely analogous. For each permutation of the
letters indexed by $Z$, there are $n$ admissible positions for $e_{1}$.
Hence $\dim_{\mathbb{Q}}\mathsf{R}_{n}=n\cdot n!$, proving (ii). 
\end{proof}

We now give an explicit expansion of a sandwiched cyclic sum in the
basis of $\mathsf{R}_{n}$ given in \Cref{thm:full-basis}(ii). For
a word $Y$, let $\overleftarrow{Y}$ denote its reversal, with $\overleftarrow{1}=1$.
\begin{prop}
\label{prop:hoffman-expansion}Let $U$ and $B$ be words such that
$UB$ is a permutation of the letters indexed by $Z$, and put $m=|B|\ge1$.
Then 
\begin{equation}
S(e_{0}Ue_{1};B)=e_{0}\left(\sum_{\rho\in\mathbb{Z}/m\mathbb{Z}}\ \sum_{B^{\rho}=XY}(-1)^{|Y|}X\shuffle H(\overleftarrow{Y}\shuffle U)\right)e_{1}.\label{eq:hoffman-expansion}
\end{equation}
The sum includes the cuts with $X=1$ or $Y=1$.
\end{prop}

\begin{proof}
By \Cref{thm:simple,thm:full-basis}, both sides lie in $e_{0}\mathsf{R}_{n}e_{1}$.
Thus, after removing the endpoints, it suffices to compare the terms
containing $e_{1}$. On the left, these terms sum to $\sum_{\rho}Ue_{1}B^{\rho}$
by the definition of $S$. On the right, replace $H(W)$ by $We_{1}-e_{1}\shuffle W$.
For each $\rho$, the second term cancels by the shuffle antipode
identity
\[
\sum_{D=XY}(-1)^{|Y|}X\shuffle\overleftarrow{Y}=\sum_{D=XY}(-1)^{|X|}\overleftarrow{X}\shuffle Y=\mathbf{1}_{\{D=1\}}.
\]
Splitting $X=PQ$ at the position of $e_{1}$ in the remaining shuffles
gives
\[
\begin{aligned} & \sum_{\rho}\sum_{B^{\rho}=PQY}(-1)^{|Y|}(P\shuffle\overleftarrow{Y}\shuffle U)e_{1}Q\\
 & \quad=\sum_{\rho}\sum_{B^{\rho}=QD}\left(U\shuffle\sum_{D=YP}(-1)^{|Y|}\overleftarrow{Y}\shuffle P\right)e_{1}Q=\sum_{\rho}Ue_{1}B^{\rho},
\end{aligned}
\]
where we cyclically rotated $PQY$ to $QYP$ and applied the shuffle
antipode identity to $D=YP$.
\end{proof}

\subsection*{Acknowledgements}

This work was supported by JSPS KAKENHI Grant Number JP22K03244. The
second author was supported by the National Science and Technology
Council (NSTC) of Taiwan under grant numbers 111-2115-M-002-003-MY3
and 113-2115-M-002-007-MY3.

\subsection*{Use of AI}

The authors used ChatGPT for mathematical discussions and assistance
with the exposition and English prose of this manuscript. All mathematical
arguments were independently verified by the authors, who reviewed
the final manuscript and take full responsibility for its content.

\end{document}